\documentclass[11pt,a4paper,oneside,reqno]{amsart}

\usepackage{amsmath, amsthm, amsopn, amssymb}
\usepackage{mathtools, thmtools, thm-restate, setspace}
\usepackage{bbm}
\usepackage{comment}
\usepackage{enumerate}
\usepackage{enumitem}
\usepackage{hyperref}
\usepackage{cleveref}

\usepackage{stmaryrd} 
\usepackage{xcolor}

\usepackage{geometry}
\usepackage{tikz}
\usetikzlibrary{arrows.meta}

\definecolor{regionMagenta}{HTML}{C52B96}
\definecolor{regionCyan}{HTML}{009FC2}
\definecolor{regionGreen}{HTML}{69A13B}
\definecolor{regionYellow}{HTML}{C5AE00}
\definecolor{regionOrange}{HTML}{E58B3D}
\definecolor{pointGray}{HTML}{50545A}

\newcommand{\BlueFamily}{\mathcal{F}_i}

\tikzset{
  outline/.style={
    line width=1.1pt,
    line join=round,
    line cap=round
  },
  leader/.style={
    line width=.85pt,
    -{Stealth[length=2mm]}
  },
  point/.style={
    draw=pointGray,
    line width=1.1pt,
    line cap=round
  },
  every node/.style={
    font=\large,
    inner sep=2pt
  }
}

\newcommand{\InitialDiagram}{%
  \draw[outline, regionOrange, rounded corners=2pt]
    (2.75,2.05) rectangle (8.05,4.40);

  \draw[outline, regionGreen]
    (4.20,2.20) rectangle (7.90,4.25);
  \draw[outline, regionCyan]
    (4.20,2.32) rectangle (6.08,4.13);

  \draw[outline, regionMagenta]
    (0,0) rectangle (4.20,6.00);

  \node[regionMagenta, font=\Large] at (2.10,6.43) {$I$};
  \node[regionCyan, anchor=south] at (5.18,4.49)
    {$F\in\BlueFamily$};
  \node[regionGreen, anchor=south] at (7.15,4.49)
    {$F'\in\mathcal{G}_i^{*}$};
  \node[regionOrange, anchor=north] at (7.10,1.90)
    {$E'\in\mathcal{G}_{i-1}$};

  \draw[point] (5.05,3.07) -- (5.25,3.27)
               (5.05,3.27) -- (5.25,3.07);
  \node[pointGray, anchor=south west] at (5.15,3.29) {$u$};

}

\newcommand{\ModifiedDiagram}{%
  \draw[outline, regionOrange, rounded corners=3pt]
    (-.20,-.20) -- (3.32,-.20)
    -- (3.32,2.00) -- (7.92,2.00)
    -- (7.92,4.37) -- (3.32,4.37)
    -- (3.32,6.20) -- (-.20,6.20) -- cycle;

  \draw[outline, regionMagenta]
    (0,0) -- (3.10,0)
    -- (3.10,2.20) -- (5.83,2.20)
    -- (5.83,4.15) -- (3.10,4.15)
    -- (3.10,6.00) -- (0,6.00) -- cycle;

  \draw[outline, regionYellow]
    (1.62,2.22) rectangle (2.94,4.14);
  \draw[outline, regionYellow]
    (6.02,2.22) rectangle (7.71,4.14);

  \draw[outline, regionMagenta]
    (4.37,2.99) rectangle (4.81,3.43);
  \draw[point] (4.49,3.11) -- (4.69,3.31)
               (4.49,3.31) -- (4.69,3.11);
  \draw[leader, pointGray]
    (4.59,3.34) -- (4.78,4.48);
  \node[pointGray, anchor=south west] at (4.79,4.47) {$u$};

  \node[regionMagenta, font=\Large] at (1.55,6.52) {$J$};

  \draw[regionYellow, line width=.85pt, line cap=round]
    (2.80,2.22)
    .. controls (3.48,1.70) and (4.12,1.47) .. (5.10,1.47)
    .. controls (6.77,1.47) and (6.92,1.52) .. (6.92,2.22);
  \draw[leader, regionYellow]
    (5.10,1.47) -- (5.10,1.00);
  \node[regionYellow, anchor=north] at (5.10,.88) {$T$};

  \draw[leader, regionOrange]
    (2.90,-.20) to[out=-90,in=180] (3.50,-.72);
  \node[regionOrange, anchor=west] at (3.58,-.72) {$Z$};
}

\declaretheorem[name=Theorem,parent=section]{theorem}
\declaretheorem[name=Lemma,sibling=theorem]{lemma}
\declaretheorem[name=Corollary,sibling=theorem]{corollary}
\declaretheorem[name=Conjecture,sibling=theorem]{conjecture}
\declaretheorem[name=Proposition,sibling=theorem]{prop}

\newcommand{\Min}{\operatorname{Min}_{\subseteq}}

\newcommand{\NN}{\mathbb{N}}

\newcommand{\cF}{\mathcal{F}}
\newcommand{\cG}{\mathcal{G}}
\newcommand{\cH}{\mathcal{H}}
\newcommand{\cI}{\mathcal{I}}
\newcommand{\cL}{\mathcal{L}}
\newcommand{\cK}{\mathcal{K}}

\newcommand{\cQ}{\mathcal{Q}}

\newcommand{\cS}{\mathcal{S}}

\renewcommand{\Pr}{\mathbb{P}}
\newcommand{\Ex}{\mathbb{E}}

\newcommand{\eps}{\varepsilon}

\renewcommand{\le}{\leqslant}
\renewcommand{\ge}{\geqslant}

\renewcommand{\leq}{\leqslant}
\renewcommand{\geq}{\geqslant}
\renewcommand{\le}{\leqslant}
\renewcommand{\ge}{\geqslant}
\renewcommand{\to}{\rightarrow}

\title{Containers meets Park--Pham}

\author{Marcelo Campos \and Xinbu Cheng}

\address{IMPA, Estrada Dona Castorina 110, Jardim Bot\^anico, Rio de Janeiro, 22460-320, Brasil}

\email{\{marcelo.campos, xinbu.cheng\}@impa.br}

\thanks{MC was supported by Serrapilheira (grant R-2412-51283) and by FAPERJ (Proc. E09/2025 204.439/2025); and XC was supported by CNPq}

\begin{document}

\begin{abstract}
We prove a hypergraph container lemma with logarithmic dependence on the parameters, which has significant applications in probabilistic combinatorics. In particular, it has been used by Campos, Dahia, Marciano and Mota to 
improve the best known bounds on the size Ramsey numbers of graphs with bounded maximum degree, and by Campos, Morris, Morris and Riordan to show that with high probability $G(n,p)$ is universal for spanning graphs of maximum degree $\Delta$ for all $p\geq n^{-\frac{2}{\Delta+2}+o(1)}$. The key tool in the proof is a container lemma of Campos and Samotij.
\end{abstract}

\maketitle

\section{Introduction}
The study of thresholds for monotone properties is one of the most important topics in probabilistic combinatorics, dating back to the foundational work of Erd\H{o}s and Rényi~\cite{ER1960}. The general set-up is that we are given some hypergraph $\cH$, with vertex set $V$, and would like to understand $\Pr(V_p \in \cI(\cH))$, where $\cI(\cH)$ is the family of independent sets of $\cH$ and $V_p$ is a $p$-random subset of $V$. Both the question of determining the threshold for specific monotone properties~\cite{B1981,DSS,JKV, M2019, RR1995} and that of finding general theorems which characterize these thresholds in general~\cite{BT1987,FK,KKL,KLLM,Talagrand} have been extensively studied.

The Kahn--Kalai conjecture~\cite{KK2007}, now known as the Park--Pham theorem~\cite{PP2024}, was for many years one of the most interesting open questions in this area. Its statement allows one to predict, up to a logarithmic factor, the threshold above which a $p$-random set will have some given monotone property with high probability. Given a hypergraphs $\cH$ and $\cG$ we say that $\cG$ is a cover for $\cH$ if for all $E\in \cH$ there exists non-empty $E'\in \cG$ such that $E'\subset E$. The conjecture then states that if $p\geq C q \log n$ and $$w_q(\cG):=\sum_{E\in \cG}q^{|E|} \geq 1/2 $$ for every cover $\cG$ of $\cH$ then $$\Pr\big(V_p\in \cI(\cH)\big)\leq 1/2\, \, .$$

A parallel line of inquiry concerns understanding which subsets $X\subseteq V_p$ lie in $ \cI(\cH)$. That is, determining which subsets of a random set will have some given monotone property. After significant works on this type of question during the 1990s and 2000s~\cite{KLR1996,KLR1997,GSS2004}, powerful general methods were introduced by Conlon and Gowers~\cite{ConlonGowers} and by Schacht~\cite{Schacht} to predict the threshold for extremal properties of the independent sets in $V_p$.

A few years later, Balogh, Morris and Samotij~\cite{BMS2015} and Saxton and Thomason~\cite{ST2015} introduced a third method for understanding these questions: the method of hypergraph containers. This is a powerful tool for understanding the independent sets of a hypergraph $\cH$ which has since been applied in dozens of articles, settling many important questions in probabilistic combinatorics (see, for example, the survey~\cite{BMS-survey}). This method (as do the methods of~\cite{ConlonGowers, Schacht}) allows one to get much more information about $\cI(\cH)$ in certain regimes, but only when the uniformity of $\cH$ is bounded. On the other hand many hypergraphs encoding natural monotone properties don't have bounded uniformity. This is why the Kahn--Kalai conjecture is so interesting: it doesn't require any condition on the hypergraph.

In a breakthrough result, the fractional version of this conjecture (proposed by Talagrand~\cite{Talagrand2010}) was proved by Frankston, Kahn, Narayanan and Park~\cite{FKNP2021} (using an important lemma introduced by Alweiss, Lovett, Wu and Zhang~\cite{ALWZ2021}). A few years later, Park and Pham~\cite{PP2024} proved the Kahn--Kalai conjecture with a beautiful proof. These results can already resolve many fundamental questions in probabilistic combinatorics. However, one can't directly apply these techniques in cases where a very strong probability bound is necessary or when one would like to understand whether subsets of $V_p$ lie in $\cI(\cH)$.

Therefore, in many situations that arise naturally in probabilistic combinatorics, one would like to combine the detailed information on $\cI(\cH)$ that the method of hypergraph containers provides with the flexibility of having only logarithmic dependence on the uniformity given by the Park--Pham theorem. The original  hypergraph container method had an exponential dependence on the uniformity, meaning it could only be applied when the uniformity of the hypergraph is sublogarithmic in the number of vertices. To improve this situation, Balogh and Samotij~\cite{BS2020} proved an efficient container theorem, with polynomial dependence on the uniformity. Campos and Samotij~\cite{CS2024} introduced a hypergraph container lemma which doesn't have any dependence on the uniformity of $\cH$, but has unusual conditions (see \ref{item:good-prob-all} in Theorem~\ref{HCL:hardcore}) that are hard to apply in practice (though it was applied successfully in~\cite{ACDFM2025}). When deducing the more practical versions of the hypergraph container lemma Campos and Samotij obtained a quadratic dependence on the uniformity.

The main purpose of this article is to provide a hypergraph container lemma with logarithmic dependence, similar to the Park--Pham theorem, and a condition which is easy to work with. We will deduce this hypergraph container lemma from the one with no dependence on the uniformity from Campos and Samotij, transforming their more unusual condition into a condition on the weight of the smallest cover.

\begin{theorem}
  \label{HCL:cover}
  Let $\cH$ be an $r$-bounded hypergraph\footnote{We say $\cH$ is $r$-bounded if for all $E\in \cH$ it holds that $|E|\leq r$.} with an $n$ vertex set $V$ and $\kappa=(\log n)(\log r)$.
  For every $0<q<\delta<1/2$, there exists a family $\cS \subseteq 2^{V}$ and functions
  \[
    f \colon \cI(\cH)\to \cS
    \qquad \text{and} \qquad
    g \colon \cS\to 2^{V}
  \]
  such that:
  \begin{enumerate}[label=(\alph*)]
  \item
    \label{item:small-fingerprint}
    Each $S \in \cS$ has at most $2^{8} \kappa q n/ \delta$ elements.
  \item For all $I\in \cI(\cH)$ we have $f(I)\subset I\subset g(f(I))$.\label{item:containers}
  \item \label{item:small-cover}
    For every $I\in \cI(\cH)$ and $C=g(f(I))$ there exists a hypergraph $\cF$ with
    \[
      w_q(\cF) \le \delta q|C|
    \]
    that covers $\cH[C]$.
  \end{enumerate}
\end{theorem}

The more well-known statement of the hypergraph container lemma writes the conditions in terms of codegrees of the hypergraph $\cH$. It turns out that the statement in terms of covers implies the usual statement (see Theorem~\ref{HCL:codeg}). However the statement in terms of codegrees loses important information and ends up being too weak for the intended applications of Theorem~\ref{HCL:cover} (see Subsection~\ref{sec:usual_HCL}).

We note that for bounded $r$, Theorem~\ref{HCL:cover} doesn't imply the usual hypergraph container lemma, because of this extra factor of $\log n$ in the bound on the size of $S\in \cS$. This is not too important for most new applications, since one would apply this theorem (instead of the already known ones) in situations where $r$ is polynomial in $n$, so it would only incur a $(\log r)^2$ factor. We believe the $\log n$ factor can be removed, and it would be interesting to do so. This would save a factor of $\log n$ in the applications, and also match the factor obtained by Park--Pham.

The family $\cS$ and the functions $f$ and $g$ in this theorem will be the same as in Theorem E in~\cite{CS2024} (see Theorem~\ref{HCL:hardcore}) which provides a cover $\cG$ for $\cH[C]$ with certain special properties. In Lemma~\ref{lem:main} we will show these special properties imply that there exists a cover $\cF$ of $\cG$ satisfying $w_q(\cF) \le \delta q|C|$. 

From a slight variant of Theorem~\ref{HCL:cover} we are able to prove the following consequence. 
\begin{theorem}\label{cor:prob_bound}
Given $r, n\in \NN$, $0<q <\delta<1/2$, $\kappa=(\log n)(\log r)$ and $$p\geq \frac{2^{12}\log (1/\delta)}{\delta} \kappa q  \, ,$$ the following holds. If $\cH$ is an $n$ vertex $r$-bounded hypergraph such that for any cover $\cG$ of $\cH$ we have $w_q(\cG)\geq 4\delta qn$, then $$\Pr(V_p \in \cI(\cH))\leq \exp(-\delta pn) \, .$$
\end{theorem}
This theorem is optimal up to logarithmic factors when $\delta$ is constant. To see this, a simple application of Harris' inequality (see Proposition 1.1 in~\cite{CS2024}) gives $$\Pr(V_q\in \cI(\cH))\geq \exp(-2w_q(\cG))\, ,$$ for all $\cG$ which cover $\cH$.

This theorem may be seen as a strengthening of both the Park--Pham theorem and Janson's inequality in the situation that there is no cover with $w_q(\cG)< 4\delta qn$ and $\delta>0$ is a fixed constant. Under the conditions of Theorem~\ref{cor:prob_bound} on $\cH$, by applying the best known bound that was deduced from the Park--Pham lemma, by Bell~\cite{Bell2023}, one obtains $$\Pr(V_p \in \cI(\cH))\leq r\exp\left( -\frac{p}{2^7 q}\right) $$ for all $p\geq q\geq \frac{1}{4\delta n}$. This probability bound matches Theorem~\ref{cor:prob_bound} when $q=\frac{1}{4\delta n}$, but it's worse than Theorem~\ref{cor:prob_bound} when $q$ is much larger than $\frac{1}{4\delta n}$.  On the other hand Janson's inequality gives a probability bound of the type $$\Pr(V_p \in \cI(\cH))\leq \exp \left(-\frac{\delta pn}{8r^2}\right) \, ,$$ under these same conditions on $\cH$, but requires that $p\geq 4r^2 q$ (see Proposition 1.1 in~\cite{CS2024}) and proves a weaker probability bound when $r$ is large. On the other hand, one issue for Theorem~\ref{cor:prob_bound} is that we need a fairly strong lower bound on $p$ when $\delta$ is small, which we don't need for the Park--Pham Theorem or Janson's inequality. In this direction we conjecture the following strengthening. 
\begin{conjecture}\label{conj:prob_bound}
There exists $\beta>0$ such that for any $r, n\in \NN$, $0<q <\delta<1/2$ and $$p\geq \beta (\log r) q  \, ,$$ the following holds. If $\cH$ is an $n$ vertex $r$-bounded hypergraph such that for any cover $\cG$ of $\cH$ we have $w_q(\cG)\geq 4\delta qn$, then $$\Pr(V_p \in \cI(\cH))\leq \exp(-\delta pn) \, .$$
\end{conjecture}
If true, this conjecture would give a precise answer to Question~7.1 in~\cite{CS2024}. We believe it would be a very useful tool in probabilistic combinatorics; in Subsection~\ref{subsec:universality} we discuss one application for this conjecture.

\subsection{Size Ramsey numbers and Ramsey properties of $G(n,p)$}

Determining the size Ramsey number of a graph $H$ is a well known problem in Ramsey theory. Given graphs $H$ and $G$, we write $G \xrightarrow{} H $ if for all $2$-colorings of $E(G)$ there exists a monochromatic copy of $H$. Define the size Ramsey number of a graph $H$ to be $$ \hat{R}(H):=\min \left\{e(G):\, G\xrightarrow{} H\right\} .$$ A case of particular interest is when $H$ has bounded degree, with $v(H)=n$ and $\Delta(H)\leq \Delta$. In this case the best known lower bounds were proved by Tikhomirov~\cite{T2022} who showed that $\hat{R}(H)\geq \exp(c\sqrt{\log n}) n$, for some $H$ with $v(H)=n$ and $\Delta(H)=3$, building upon an earlier result of Rödl and Szemerédi~\cite{RS2000}.

On the other hand, the best known upper bounds all use the sparse regularity method for random graphs. The method was pioneered in this context by Kohayakawa, Rödl, Schacht and Szemerédi~\cite{KRSS2011}, who showed that $$\hat{R}(H)\leq n^{2-\frac{1}{\Delta}+o(1)} .$$ For $\Delta=3$ this was improved by Conlon, Nenadov and Truji\'c~\cite{CNT2022} and then by Dragani\'c and Petrova~\cite{DP2025} who showed that $$\hat{R}(H)\leq n^{\frac{3}{2}+o(1)}\, .$$   For $\Delta\geq 4$ the best known result by Allen and Böttcher~\cite{AB2022} is that $$\hat{R}(H)\leq n^{2-\frac{1}{\Delta-1}+o(1)}\, . $$ These results seem to hit a barrier of what is possible with the sparse regularity method applied to $G(n,p)$.

In parallel work by Campos, Dahia, Marciano and Mota~\cite{CDMM2026+}, Theorem 1.1 is used to substantially improve this upper bound on the size Ramsey numbers of bounded degree graphs.

\begin{theorem}[Campos, Dahia, Marciano and Mota~\cite{CDMM2026+}]
For all $\Delta\geq 2$ fixed and $H$ satisfying $v(H)=n$ and $\Delta(H)\leq \Delta$ it holds that
$$
    \hat R(H) \leq O_{\Delta}(n^{2-\frac{2}{\Delta+2}})\, .
$$
\end{theorem} 
This theorem improves the best known bounds, by a polynomial factor, for all $\Delta\geq 5$. In fact in~\cite{CDMM2026+}, they even show a slightly stronger bound, which matches the bound obtained in~\cite{DP2025} for $\Delta=3$ and improves the bounds in~\cite{AB2022} for all $\Delta\geq 4$.

The size Ramsey problem is closely related to the Ramsey properties of $G(n,p)$. In a celebrated result, Rödl and Ruci\'nski~\cite{RR1995} showed that for each fixed $H$ and all $n$ large enough with high probability $$G(n,p) \xrightarrow{} H \quad \text{for all}\quad p\geq C n^{-\frac{1}{m_2(H)}}\, ,$$ whenever $m_2(H)\geq 1$, where $$m_2(H):= \max\left\{\frac{e(F)-1}{v(F)-2}:~F\subset H,~v(F)\geq 3\right\}\, ,$$ and that with high probability $G(n,p) \not\xrightarrow{} H$ if $p\leq  c n^{-\frac{1}{m_2(H)}}$ and $H$ is not a forest.

Campos, Dahia, Marciano and Mota use Theorem~\ref{HCL:cover} to show that with high probability $$G(n,p) \xrightarrow{} H \quad\text{for all}\quad p\geq C n^{-\frac{1}{m_2(H)}}(\log n)^2\, ,$$ whenever $\Delta(H)=O(1)$, $m_2(H)\geq 1$ and $v(H)\leq cn$. The point is that in this result the size of $H$ is allowed to grow linearly with $n$. This result is optimal up to the $(\log n)^2$ term, whenever $H$ is not a forest. Before this work such a statement for $p=n^{-\frac{1}{m_2(H)}+o(1)}$ was only known when $v(H)=n^{o(1)}$ or for specific classes of $H$ (such as $H$ with $\Delta(H)\leq 3$ containing a $K_4$~\cite{CNT2022} or $\Delta(H)\leq 4$ containing a $K_5$~\cite{AB2022}).

\subsection{Spanning universality for bounded degree graphs}\label{subsec:universality}
The study of the threshold for $G(n,p)$ containing a certain spanning graph $H$ has attracted a lot of attention throughout the years. The threshold for containing a specific graph $H$ was resolved for all $H$ up to a logarithmic factor as a consequence of the fractional version of the Kahn--Kalai conjecture proved by Frankston, Kahn, Narayanan and Park~\cite{FKNP2021}. 

On the other hand, an important direction that remains open is the threshold for $G(n,p)$ to contain all graphs $H$ on $n$ vertices with $\Delta(H)\leq \Delta$ simultaneously. We say a graph $G$ is $(\Delta, m)$-universal if it contains a copy of each graph $H$ on $m$ vertices with $\Delta(H)\leq \Delta$.

In this direction the best know result was proved by Ferber and Nenadov~\cite{FN2018} who showed that with high probability $G(n,p)$ is $(\Delta,n)$-universal when $p\geq n^{-\frac{1}{\Delta -1/2}+o(1)}$. This improves upon a previous result of Dellamonica, Kohayakawa, Rödl and Ruci\'nski~\cite{DKRR2015} who showed universality for $p\geq n^{-\frac{1}{\Delta}+o(1)}$.

In parallel work Campos, Morris, Morris and Riordan~\cite{CMMR2026+} used Theorem~\ref{cor:prob_bound} to improve the bounds on the threshold for universality for all $\Delta\geq 4$.
\begin{theorem}[Campos, Morris, Morris and Riordan~\cite{CMMR2026+}]
For all $\Delta \geq 2$ and $\eps >0$ if $$p\geq n^{-\frac{2}{\Delta+2}+\eps}$$ then with high probability $G(n,p)$ is $(\Delta, n)$-universal.
\end{theorem} 

This result is close to sharp since if $p\leq n^{-\frac{2}{\Delta+1}}$ then with high probability $G(n,p)$ doesn't contain a $K_{\Delta+1}$-factor\footnote{Which is an union of vertex disjoint copies of $K_{\Delta+1}$ covering all vertices.}, and so in this case $G(n,p)$ is not $(\Delta, n)$-universal. In~\cite{CMMR2026+}, the authors also show that Conjecture~\ref{conj:prob_bound}, which removes the dependence on $\delta$ from the lower bound on $p$ in Theorem~\ref{cor:prob_bound}, would imply the threshold for $G(n,p)$ to be $(\Delta,n)$-universal is $n^{-\frac{2}{\Delta+1}+o(1)}$. 

A natural extension of this universality problem is that $G$ is $(\Delta, d, m)$-universal if it contains a copy of each $d$-degenerate graph $H$ on $m$ vertices with $\Delta(H)\leq \Delta$. Ferber and Nenadov~\cite{FN2018} also showed that for all $2\leq d\leq \Delta$ if $p\geq n^{-\frac{1}{2d}+o(1)}$ with high probability $G(n,p)$ is $(\Delta, d , n)$-universal. In this direction Campos, Morris, Morris and Riordan~\cite{CMMR2026+} also show that for all fixed $1\leq d\leq \Delta$ and $$p\geq n^{-\frac{1}{d}+\eps}$$ with high probability $G(n,p)$ is $(\Delta, d , n)$-universal. This is optimal, up to a $n^{\eps}$ factor, since any graph $G$ which is $(2d+1, d , n)$-universal must satisfy $$e(G)\geq cn^{2-\frac{1}{d}}\, ,$$ for some constant $c$ depending on $d$.

\subsection{Acknowledgments}
We would like to thank João Pedro Marciano and Robert Morris, for fruitful discussions during the development of this paper and helpful comments on an earlier version of the manuscript. We would also like to thank Gabriel Dahia and Julian Sahasrabudhe for suggestions on an earlier version of the manuscript and Gabriel Dahia for formalizing the proof in Lean. Finally we would like to thank Wojciech Samotij for many insightful discussions on the topic of hypergraph containers throughout the years.

\subsection{AI usage statement}
This work started in August 2026 when ChatGPT 5.6 Sol improved the dependence in Container Theorem A in~\cite{CS2024} from $O(r^2)$ to $O(r)$, a slightly modified version of this proof is presented in Appendix~\ref{app:GPT-proof}. This improvement doesn't give any new applications by itself, but its proof contained an important switching lemma (Lemma~\ref{lem:simple-switching}). 

When prompted to improve the bounds further ChatGPT was unable to do so and did not contribute any additional ideas that we use in the proof. The authors then came up with an approach using a variant of this switching lemma; this is the main proof presented in this paper which gives the dependence $O((\log n)^2)$ necessary for the applications.

ChatGPT 5.6 Sol was also used to test various earlier approaches that didn't work. ChatGPT 6.2 Astra was used to point out small mistakes and typos in an earlier draft of this paper, generate a figure in Tikz and to insert the bibliography. We also tested Conjecture~\ref{conj:prob_bound} in Fable 5.2 and ChatGPT 6.2 Astra and neither could prove or disprove it. Fable 5.2 also provided an example showing that the $\log r$ factor in Conjecture~\ref{HCL:optimal} is necessary.

\section{Proof of the main theorems}
To prove Theorem~\ref{HCL:cover} we will use the family of containers given by the following theorem.
\begin{theorem}[Theorem~E in~\cite{CS2024}]
  \label{HCL:hardcore}
  Let $\cH$ be a hypergraph with an $n$ vertex set $V$.
  For every $0<p<\alpha<1/2$, there exists a family $\cS \subset 2^{V}$ and functions
  \[
    f \colon \cI(\cH)\to \cS
    \qquad \text{and} \qquad
    g \colon \cS\to 2^{V}
  \]
  such that:
  \begin{enumerate}[label=(\alph*)]
  \item
    \label{item:small-fingerprint-hardcore}
    Each $S \in \cS$ has at most $pn/ \alpha$ elements.
  \item For all $I\in \cI(\cH)$ we have $f(I)\subset I\subset g(f(I))$.
  \item \label{item:good-prob-all}
    For every $I\in \cI(\cH)$ and $C=g(f(I))$ there exists a hypergraph $\cG$, with $|E|\geq 2$ for all $E\in \cG$, that covers $\cH[C]$ and such that for all $X\in \cI(\cG)$ we have
    \[
      \Pr(X\subset C_p~|~C_p\in \cI(\cG))\geq (1-\alpha)^{|X|}p^{|X|}
    \]
  \end{enumerate}
\end{theorem}

We remind the reader that statement of Theorem~\ref{HCL:cover} is very similar to Theorem~\ref{HCL:hardcore}, with the changes being the different parameters in condition~\ref{item:small-fingerprint-hardcore} and the condition~\ref{item:good-prob-all}. We will choose the functions $f$ and $g$, and the family $\cS$, in Theorem~\ref{HCL:cover} to be exactly the same as in Theorem~\ref{HCL:hardcore}. We will then choose the parameters $q=p/16$ and $\delta=16 \kappa \alpha$ so we will have $$|S|\leq pn/\alpha = 2^8  \kappa q n/\delta \, . $$ The main work in this paper will then be translating from the condition~\ref{item:good-prob-all} in Theorem~\ref{HCL:hardcore} that there exists a cover $\cG$ of $\cH[C]$ satisfying  \[
      \Pr(X\subset C_p~|~C_p\in \cI(\cG))\geq (1-\alpha)^{|X|}p^{|X|}
    \]
    for all $X\in \cI(\cG)$ to condition~\ref{item:small-cover} in Theorem~\ref{HCL:cover} that there exists a `small' cover $\cF$ of $\cH[C]$. One slightly strange fact about Theorem~\ref{HCL:hardcore} is that even if $\cH$ is $r$-bounded we can't guarantee that $\cG$ is $r$-bounded, since the condition in item~\ref{item:good-prob-all} is not robust to changes to $\cG$. On the other hand, we will use the fact that if $\cH$ is $r$-bounded then $$\cG^{\leq r}:= \{E\in \cG\, :\, |E|\leq r\}$$ is a cover for $\cH[C]$. Therefore the main lemma we prove in this article guarantees that $\cG^{\leq r}$ admits a cover $\cF$ with $w_q(\cF) \le 16 \kappa \alpha q|C|$, where $\kappa= (\log n)(\log r)$ and $q=p/16$.
    
\begin{lemma}\label{lem:main}
Let $\kappa=(\log |C|)(\log r)$ and $\cG$ be a hypergraph, with $V(\cG)=C$ and $|E|\geq 2$ for all $E\in \cG$, such that for all $X\in \cI(\cG)$ we have 
	\begin{equation}\label{eq:prob_lb}
      \Pr(X\subset C_p~|~C_p\in \cI(\cG))\geq (1-\alpha)^{|X|}p^{|X|}\, .
	\end{equation}
    Then there exists $\cF$ a cover for $\cG^{\leq r}$ with $$w_{p/16}(\cF)\leq \kappa\alpha p|C| \, .$$
\end{lemma}
To prove this lemma in Section~\ref{sec:main}, we construct $\cF$ from $\cG$ by taking inspiration from the proof of the Park--Pham theorem. We will sample sets $X_1,\ldots , X_s$ satisfying $\bigcup_{i=1}^{s} X_i \in \cI(\cG)$ and take $\cF$ to be a suitable family of `fragments' of $\cG$ with respect to these sets.

Now, to finish the proof of Theorem~\ref{HCL:cover} we will only need to apply Lemma~\ref{lem:main} to each $\cG$ given by Theorem~\ref{HCL:hardcore}.

\begin{proof}[Proof of Theorem~\ref{HCL:cover}]
First if $q\geq \frac{\delta}{2^8 \kappa}$ we may just set $f(I)=g(f(I))=I$ for each independent set and set $\cF=\emptyset$ (that is the hypergraph with no edges, which covers $\cH[I]=\emptyset$), this way conditions~\ref{item:containers} and~\ref{item:small-cover} trivially hold. Condition~\ref{item:small-fingerprint} also holds easily since $$|f(I)|=|I|\leq n \leq 2^8 \kappa q n/\delta \, .$$ 

The more interesting case is when $q<\frac{\delta}{2^8 \kappa}$. In this situation, we apply Theorem~\ref{HCL:hardcore} with $p=16 q$ and $\alpha=\delta/ 16\kappa$, and set $f$, $g$ and $\cS$ in Theorem~\ref{HCL:cover} to be given by this application of Theorem~\ref{HCL:hardcore}. Notice that condition~\ref{item:containers} immediately holds because of the analogous condition in Theorem~\ref{HCL:hardcore}. Condition~\ref{item:small-fingerprint} also holds because for any $S=f(I)$ we have $$|S|\leq pn/\alpha = 2^8 \kappa q n/\delta\, .$$ 

Finally, fix $C=g(f(I))$ and $\cG$ given by Theorem~\ref{HCL:hardcore}. Since $\cH$ is $r$-bounded and $\cG$ is a cover for $\cH[C]$, then $\cG^{\leq r}$ is also a cover for $\cH[C]$. By \ref{item:good-prob-all} in Theorem~\ref{HCL:hardcore} we have that the condition~\eqref{eq:prob_lb} in Lemma~\ref{lem:main} holds and therefore there exists a cover $\cF$ for $\cH[C]$ with $$w_q(\cF)=w_{p/16}(\cF)\leq \kappa \alpha p |C| \leq \delta q |C| \, , $$ which shows condition~\ref{item:small-cover} in Theorem~\ref{HCL:cover} holds.
\end{proof}

\subsection{A weaker version of Theorem~\ref{cor:prob_bound}}
In this section we deduce the following weaker version of Theorem~\ref{cor:prob_bound}.
\begin{theorem}\label{cor:prob_bound-weak}
Given $r, n\in \NN$, $0<q <\delta<1/2$, $\kappa=(\log n)(\log r)$ and $$p\geq \frac{2^{12}\log (1/\delta)}{\delta^2} \kappa q  \, ,$$ the following holds. If $\cH$ is an $n$ vertex $r$-bounded hypergraph such that for any cover $\cG$ of $\cH$ we have $w_q(\cG)\geq 4\delta qn$, then $$\Pr(V_p \in \cI(\cH))\leq \exp(-\delta pn) \, .$$
\end{theorem}
The only difference to Theorem~\ref{cor:prob_bound} is that dependence on $\delta$ is quadratic instead of linear. We postpone the proof of Theorem~\ref{cor:prob_bound} to Appendix~\ref{app:container_large_C}, since it requires a more technical variation of Theorem~\ref{HCL:cover}. However the proof will be very similar to the one presented in this section. To prove Theorem~\ref{cor:prob_bound-weak} we apply Theorem~\ref{HCL:cover} and union bound over all fingerprints $S\in \cS$.
\begin{proof}[Proof of Theorem~\ref{cor:prob_bound-weak}]
Apply Theorem~\ref{HCL:cover} with parameters $q$ and $\delta$ given by the statement of Theorem~\ref{cor:prob_bound}.  Now using condition~\ref{item:containers} we may bound \begin{align*}
&\Pr(V_p\in \cI(\cH))\leq \sum_{S\in \cS}\Pr(S\subset V_p \, \wedge\, V_p\subset g(S))\, ,
\end{align*}
where $p\geq \frac{2^{12}\log (1/\delta)}{\delta^2}\kappa q$ as in the statement of Theorem~\ref{cor:prob_bound-weak}.
We use that $$\Pr(S\subset V_p~\wedge~ V_p\subset g(S))\leq  p^{|S|} \exp\left(-p (n-|g(S)|) \right) \, .$$
For any $S\in \cS$ and $C=g(S)$ we have by~\ref{item:small-cover} in Theorem~\ref{HCL:cover} $\cH[C]$ is covered by $\cF$ with $w_q(\cF)\leq 2\delta q n$, in this case if we take $\cG=\cF \cup \{\{u\}:~u\not \in C\}$ it forms a cover of $\cH$. Using that by the conditions of Theorem~\ref{cor:prob_bound-weak} $$4\delta q n\leq w_q(\cG)\leq w_q(\cF)+ q(n-|C|)\, ,$$ which implies that $n-|C|\geq 2\delta n$. 
Let $s=2^9 \delta^{-1}\kappa qn$, and notice that by~\ref{item:small-fingerprint} in Theorem~\ref{HCL:cover} $|S|\leq s$ for all $S\in \cS$ which gives the bound
 $$\sum_{S\in \cS}\Pr(S\subset V_p \, \wedge \, V_p\subset g(S))\leq \sum_{j=0}^s \binom{n}{j}p^j \exp(-2\delta p n) \leq  \exp(-\delta pn) \, .$$

\end{proof}


\section{Switching lemmas and the Park--Pham theorem}
In this section we will show two arguments which are not used in the proof of our main theorem, but will help us build intuition for the proof of Lemma~\ref{lem:main}. First we will see a slightly different framing on the proof of the Park--Pham theorem, which will give us some intuition about how the proof of Lemma~\ref{lem:main} should proceed. After this, we will see a `switching lemma', that was proved by GPT, which is a simpler version of the lemma we will need in the next section.
\subsection{A reminder of the proof of the Park--Pham theorem}
To motivate the proof of Lemma~\ref{lem:main} we will quickly describe the original proof of the Park--Pham theorem, however we modify the presentation to highlight certain aspects of the approach.
\begin{theorem}[Park--Pham~\cite{PP2024}]\label{thm:PP}
Let $\cG$ be an $r$-bounded hypergraph, with $V(\cG)=C$, satisfying 
	\begin{equation}\label{eq:PP-lb}
      \Pr(C_p\in \cI(\cG))> 1/2\, .
	\end{equation}
    Then there exists $\cF$ a cover for $\cG$ with $$w_{p/(64\log r)}(\cF)< 1/2 \, .$$
\end{theorem}
We remark this statement is the contrapositive of the more usual statement, normally one is interested in using the fact there is no small cover to conclude the probability is small.

To prove this statement, first we independently sprinkle sets $X_1,\ldots, X_s$, for some $s\leq \log r$ and $X_i\sim C_{p/s}$. We take a coupling such that $\bigcup_{i=1}^s X_i \subset C_p$ so that $$\Pr\bigg(\bigcup_{i=1}^s X_i\in \cI(\cG)\bigg)\geq \Pr\big(C_p\in \cI(\cG)\big)> 1/2\, .$$ We use these sets to define a cover by letting $\cG_0=\cG$ and for each $1\leq i\leq s$ $$\cK_i=\Min \big\{E\setminus X_i:\,E\in \cG_{i-1}\big\}\, ,$$ where $\Min$ denotes the minimal elements in a family.  
Define the sequence $k_1=r$ and $k_{i+1}=\lfloor k_i/2 \rfloor$, let $s$ be such that $k_s=1$, then we can define  $$\cF_i=\cK_i^{>k_{i+1}} \quad \text{and} \quad\cG_i=\cK_i^{\leq k_{i+1}} \, .$$ 

One can then prove that $\cF=\bigcup_{i=1}^s \cF_i$ is a cover for $\cG$ as long as $\bigcup_{i=1}^s X_i\in \cI(\cG)$ (see Corollary~\ref{cor:cover}). The main lemma in~\cite{PP2024} bounds the $q$-weight of $$\cF_i^{(j)}= \{F\in \cF_i:~|F|=j\} \, ,$$ for each $k_{i+1}<j\leq k_i$.
\begin{lemma}\label{lem:switching-PP}
For all $q\leq p$ it holds that 
$$\Ex w_q(\cF_i^{(j)})\leq \left(\frac{sq}{p}\right)^{j}\binom{k_{i}}{j} $$
\end{lemma}
\begin{proof}
We let $\cF_i^{(j)}(I)$ be the instance of $\cF_i^{(j)}$ when $X_i=I$.
The first point is that \begin{equation}\label{eq:bdexpp}
\Ex\, w_q(\cF_i^{(j)}) = \sum_{I\subset C}\left(\frac{p}{s}\right)^{|I|}\left(1-\frac{p}{s}\right)^{|C|-|I|}q^j \cdot |\cF_i^{(j)}(I)|\, .
\end{equation}
We will show the number of pairs $(I,F)$ with $|I|=m$, and $F\in \cF_i^{(j)}(I)$ is at most $$\binom{k_{i}}{j}\binom{|C|}{m+j}\, .$$  This can then be used together with \eqref{eq:bdexpp} to deduce the conclusion by bounding $$\Ex\, w_q(\cF_i^{(j)})\leq \sum_{m} \left(\frac{p}{s}\right)^{m}\left(1-\frac{p}{s}\right)^{|C|-m}q^j \binom{k_{i}}{j}\binom{|C|}{m+j}\leq \left(\frac{sq}{p}\right)^{j}\binom{k_{i}}{j}\, .$$

To prove this upper bound, define the function $\phi(I,F)=I\cup F$ that maps pairs $I,F$ with $|I|=m$ and $F\in \cF_i^{(j)}(I)$ to a set $J$ with $|J|=m+j$. Now given some $J=\phi(I,F)$ we remark that for any $E' \subset J$ we have $E'\setminus I \subset F$. In this case the minimality of $F$ implies that $E'\setminus I=F$ if $E'\in \cG_{i-1}$. Therefore for all $E\subset J$ with $E\in \cG_{i-1}$ we have $F\subset E$. This means that $\phi(I,F)=J$ only if $$F\subset \bigcap_{E\in \cG_{i-1}[J]} E$$ and $I=J\setminus F$. 
Using that $|E|\leq k_{i}$ for each $E\in \cG_{i-1}$, there are at most $\binom{k_{i}}{j}$ choices of a pair $I,F$ that can get mapped to a fixed $J$. 
\end{proof}
The main point of the previous argument is that we upper bound the number of pairs $(I,F)$ by the number of choices for a set $J$. The key idea we take from this is that in certain cases we can `switch' pairs $(I,F)$ for sets in some other family (in this case $J$) which we know how to count, we call this type of proof a `switching argument'.

Taking $q=\frac{p}{64s}$, one can then bound $$\Ex \, w_q(\cF)\leq \sum_{i=1}^s\sum_{j= k_{i+1}}^{k_{i}}\Ex \, w_q(\cF_i^{(j)})\leq \sum_{i=2}^{s+1}\sum_{j= k_{i}+1}^{k_{i-1}} \left(\frac{1}{64}\right)^{j}\binom{k_{i-1}}{j}\leq \sum_{i=2}^{s+1} 8^{-k_{i}-1} < 1/4\, ,$$ and so with probability at least $1/2$ we have $w_q(\cF)< 1/2$. Therefore with positive probability we have both that $\cF$ is a cover for $\cG$ (because $\bigcup_{i=1}^s X_i\in \cI(\cG)$) and $w_q(\cF)<1/2$.

\subsection{The GPT switching lemma}
The condition~\eqref{eq:prob_lb} in Lemma~\ref{lem:main} is somewhat involved, but we will see in Proposition~\ref{prop:key} that it implies that $$\Pr(C_p\in \cI(\cG))\geq \exp(-\delta p n)\, .$$ In this light we may view Lemma~\ref{lem:main} as analogous to Theorem~\ref{thm:PP}, but now with a much smaller probability lower bound and a weaker upper bound on the weight of the cover. That is, one would like to assume that\footnote{We will actually need to use the full power of condition~\eqref{eq:prob_lb} in Lemma~\ref{lem:main}, but let us now assume for illustration purposes that we only need this weaker condition.} $$\Pr(C_p\in \cI(\cH))\geq \exp(-\delta p n)\, , $$ and show there exists a cover $\cF$ for $\cH$ with $w_q(\cF)\leq 4\delta q n$. 

In the previous argument the hypergraph $\cF$ would only be a cover for $\cH$ when $C_p\in \cI(\cG)$. Now since the probability that $C_p\in \cI(\cG)$ is very small, we will need to condition on this event to guarantee that $\cF$ is a cover. On the other hand, this conditioning will break Lemma~\ref{lem:switching-PP} since its proof uses the fact $X_i\sim C_{p/s}$, with no conditioning. We will then need to prove a new switching lemma, which will compare $\Ex\, w_q(\cF^{(k)})$ with $\Ex\, w_q(\cF^{(1)})$. On the other hand, $\cF^{(1)}$ will be $1$-uniform and so we will be able to bound $\Ex\, w_q(\cF^{(1)})$ directly, see Lemma~\ref{lem:level_one} or Lemma~\ref{lem:level_one_vtx}.

Assume for now that $\cG$ is $r$-bounded (we won't be able to assume this in the main argument). We will find a cover $\cF$ for $\cG$ by sampling $X$ with distribution $C_p~|~C_p\in \cI(\cG)$ and defining $$\cF=\Min\{E\setminus X :~E\in \cG\}\, .$$ We let $\cF(I)$ be the instance of $\cF$ when $X=I$.
Define the partition function of $\cG$ to be $$Z_{\cG}(\lambda):=\sum_{m}|\cI_m(\cG)|\lambda^m$$ where $\cI_m(\cG):=\{I\in \cI(\cG)~:~|I|=m\}$. Notice that for any $I\in \cI(\cG)$ we have $$\Pr(X=I)=\frac{\lambda^{|I|}}{Z_{\cG}(\lambda)}\, ,$$ 
where we will always take $\lambda:=\frac{p}{1-p}$. 
A slightly modified version\footnote{The GPT proof did the switching to compare $\Ex [w_q(\cF^{(k)})]$ with $\Ex [w_q(\cF^{(k-1)})]$ and proceeded inductively.} of the switching lemma that was proved by GPT is then the following.

\begin{lemma}\label{lem:simple-switching}
For all $k\in \NN$ it holds that
$$\Ex\big[w_q(\cF^{(k)})\big]\leq \binom{r}{k-1}\left(\frac{q}{p}\right)^{k-1}\Ex[w_q(\cF^{(1)})] $$
\end{lemma}
\begin{proof}
We define for each $m$ and $j$ the family of legal pairs to be $$\cL_{m}^{(j)}:=\{(I,F):~I\in \cI_m(\cG)~\text{and}~ F\in \cF^{(j)}(I)\}\, ,$$ that is the pairs where $I$ is independent in $\cG$, with $|I|=m$, and $F\in \cF(I)$, with $|F|=j$. Our goal will be to show that
\begin{equation}\label{eq:boundLmkLm1}
|\cL_{m}^{(k)}|\leq \binom{r}{k-1}|\cL_{m+k-1}^{(1)}|\, .
\end{equation} 
This will be useful since \begin{equation}\label{eq:equalitycFj}
\Ex[w_q(\cF^{(j)})]= \sum_{I\in \cI(\cG)}\frac{\lambda^{|I|}}{Z_{\cG}(\lambda)}w_q(\cF^{(j)}(I))= \frac{q^{j}}{Z_{\cG}(\lambda)}\sum_{m}|\cL_{m}^{(j)}|\lambda^m \, .
\end{equation}
So assuming \eqref{eq:boundLmkLm1} we may get the conclusion we want by bounding 
\begin{align*}
&\Ex[w_q(\cF^{(k)})]= \frac{q^{k}}{Z_{\cG}(\lambda)}\sum_{m}|\cL_{m}^{(k)}|\lambda^m \leq \binom{r}{k-1}\frac{q^{k}}{Z_{\cG}(\lambda)}\sum_{m}|\cL_{m+k-1}^{(1)}|\lambda^m\\ &= \binom{r}{k-1}\left(\frac{q}{\lambda}\right)^{k-1}\frac{q}{Z_{\cG}(\lambda)}\sum_{m}|\cL_{m+k-1}^{(1)}|\lambda^{m+k-1} \leq \binom{r}{k-1}\left(\frac{q}{p}\right)^{k-1}\Ex[w_q(\cF^{(1)})]\, ,
\end{align*}
where in the last step we used that $\lambda \geq p$ and \eqref{eq:equalitycFj} with $j=1$.

We now proceed to prove \eqref{eq:boundLmkLm1}. For each $(I,F)\in \cL_{m,k}$ define $$T=T(I\cup F)=\bigcap_{\substack{E\subset I\cup F\\ E\in \cG}} E$$ and fix for each $T$ some canonical injection $\sigma_T : T\to [r]$ and fix some canonical $u\in F$ for each $F\in \cF^{(k)}(I)$. We remark that $F\cap I=\emptyset $ and so $u\not \in I$. Now we define the map $$\phi: \cL_{m}^{(k)} \to \cL_{m+k-1}^{(1)}\times \binom{[r]}{k-1}$$ by $$\phi(I,F)=(I\cup F \setminus \{u\}, \{u\}, \sigma_T(F\setminus \{u\})),$$ we will show this map is well-defined and it's an injection, which directly implies \eqref{eq:boundLmkLm1}.

We first show that $\phi$ is well-defined. We show that $J\in \cI_{m+k-1}(\cG)$, if $\phi(I,F)=(J,\{u\},L)$. Notice that for any $E\in \cG[J]$ we would have 
$$E\setminus I \subset F\setminus \{u\}$$ which contradicts the minimality of $F$, therefore $\cG[J]=\emptyset$ and so $J\in \cI(\cG)$. Additionally we have $|J|=m+k-1$ using the fact $|F|=k$, $|I|=m$ and that these sets are disjoint. Second we show that $\{u\}\in \cF(J)$, to see this take $E\in \cG$ such that $E\setminus I=F$ and in this case
$$\{u\}=E\setminus J\in \cF(J)\, .$$
Finally we show $\sigma_T(F\setminus \{u\})$ is well defined by showing that $F\subset T$. By the minimality of $F$ again for any $E\subset I\cup F$ with $E\in \cG$, we have $E\setminus I \subset F$ and therefore $E\setminus I = F$, by the minimality of $F$. We can then conclude that $F\subset T$ and so $\sigma_T(F\setminus \{u\})\in \binom{[r]}{k-1}$, since $|\sigma_T(F\setminus\{u\})|=k-1$ and $|T|\leq r$. 

Now we move on to showing $\phi$ is injective. 
Given $(J,\{u\},L)\in \cL_{m+k-1}^{(1)}\times \binom{[r]}{k-1}$ if $$\phi(I,F)=(J,\{u\},L)$$ then $J\cup \{u\}=I\cup F$ and so $T(J\cup \{u\})=T(I\cup F)$. 
Therefore $\sigma_T$ is determined (since the choice was canonical only depending on T) and we may set $F=\sigma_T^{-1}(L)\cup \{u\}$ and $I=J\setminus \sigma_T^{-1}(L)$. 
\end{proof}

We show how to use this switching lemma to obtain linear bounds in $r$ for the hypergraph container lemma in appendix~\ref{app:GPT-proof}. The main challenge ahead to prove Lemma~\ref{lem:main} is to make Lemma~\ref{lem:simple-switching} compatible with the sprinkling argument by Park--Pham. We will carry out this argument in section~\ref{sec:main}.

\section{Proof of Lemma~\ref{lem:main}}\label{sec:main}
To prove Lemma~\ref{lem:main} we would like to repeat the proof of the Park--Pham theorem, but again we will need to condition on the event $\bigcup_{i=1}^s X_i \in \cI(\cG)$ to make sure $\cF$ will be a cover. Since we would like to sample the $X_i$ one by one, we will sample each $X_i$ conditioned on $X_1,\ldots, X_{i-1}$ and on the event $\bigcup_{j=1}^i X_j \in \cI(\cG)$. We will encode this event by a sequence of hypergraphs $\cK_i$ for which $X_{i+1}\in \cI(\cK_i)$. 

Let $\cK_0=\cG$, and define $$\cK_i=\Min\{E\setminus X_i :~E\in \cK_{i-1}\}$$ and $X_i$ to be a random set with distribution $C_p \, |\, C_p\in \cI(\cK_{i-1})$. Now, we could hope to just be able to apply Lemma~\ref{lem:simple-switching} to $\cK_i$, however, the issue is that we can't guarantee that the uniformity of $\cK_i$ is decreasing. We will define a sequence of subhypergraphs $\cG_i\subset \cK_i$ such that each one has uniformity bounded by $k_i$, where $k_i$ is a decreasing sequence. We will then define a cover $\cF$ of $\cG^{\leq r}$ using these hypergraphs $\cG_i$. The definition of these hypergraphs $\cG_i$ is complicated so we will first prove some properties of $\cK_i$. The next lemma characterizes $\cK_i$ directly in terms of $\cG$.
\begin{lemma}\label{lem:ind}
$$\cK_i= \Min \left\{E\setminus \left( \bigcup_{j=1}^{i}X_j\right):~E\in \cG\right\}$$ and $$\bigcup_{j=1}^{i}X_j \in \cI(\cG)\, .$$
\end{lemma}
\begin{proof}
We prove both parts by induction on $i$, the base case holds since $\cK_0=\cG$. For the second part assume that $$U_{i-1}:=\bigcup_{j=1}^{i-1}X_j \in \cI(\cG)\, ,$$ and since $X_i\in \cI(\cK_{i-1})$ there exists no $E\in \cG$ such that $E\setminus U_{i-1}\subset X_i$ and so $$X_i \cup U_{i-1}\in \cI(\cG)\, .$$
For the first part we use that if $$\cK_{i-1}= \Min \left\{E\setminus U_{i-1}:~E\in \cG\right\}$$ then $$\cK_i= \Min  \left\{F\setminus X_i:~F\in \cK_{i-1}\right\}= \Min  \left\{\left(E\setminus U_{i-1}\right)\setminus X_i:~E\in \cG \text{ and }E\setminus U_{i-1} \text{ is minimal}\right\}\, .$$  But notice for any $E\in \cG$  such that $E\setminus U_i$ is minimal there exists some $E'\in \cG$ such that $E'\setminus U_{i}=E\setminus U_{i}$ with $E'\setminus U_{i-1}$ minimal. This means that $$\Min  \left\{\left(E\setminus U_{i-1}\right)\setminus X_i:~E\in \cG \text{ and }E\setminus U_{i-1} \text{ is minimal}\right\} = \Min  \left\{E\setminus U_i:~E\in \cG\right\}\, ,$$ as we wanted. 
\end{proof}
As explained before we will define a cover $\cF$ for $\cG^{\leq r}$ depending on $X_1,\ldots, X_s$, the main property that we will show is that $$\Ex w_q(\cF) \leq \sum_{i=1}^s 2^{-k_i+1}\Ex w_q(\cK_i^{(1)}) \, ,$$ where as in the previous section $$\cK_i^{(1)}:= \{F\in \cK_i:~|F|=1\}\, . $$ After this, to finish the proof we will just need to bound $\Ex\, w_q(\cK_i^{(1)})$, where we take the expectation over $X_1,\ldots, X_i$. We will bound $|\cK_i^{(1)}|$ for any realization of $X_1,\ldots, X_i$ by using that $$ \Pr\big(C_p \in \cI(\cK_i)\big)\leq (1-p)^{|\cK_i^{(1)}|}$$ and that, letting $U_i=\bigcup_{j=1}^i X_j$, we will show that $$\Pr\big(C_p \in \cI(\cK_i)\big)= \Pr\big(C_p \in \cI(\cG)\big)\cdot \Pr\left(U_i\subset C_p~\big|~C_p\in \cI(\cG)\right)p^{-\left|U_i\right|}\,.$$ We will lower bound this last equation by using the condition~\eqref{eq:prob_lb} in Lemma~\ref{lem:main}. To this end we need the following proposition from~\cite[Proposition~2.2]{CS2024}.
\begin{prop}
  \label{prop:key}
  Suppose that $C$ is a finite set and let $\cI \subset 2^C$ be a decreasing family of subsets. For every $p \in (0,1)$, we have
  \[
    \log \Pr(C_p \in \cI) \ge \left(|C| - \frac{\Ex\bigl[|C_p| \mid C_p \in \cI\bigr]}{p}\right) \cdot \log(1-p).
  \]
\end{prop}
This proposition is tight since one may take $\cI=2^U$ for some subset $U\subset C$, in which case $\Ex\bigl[|C_p| \mid C_p \in \cI\bigr]=p|U|$ while $\Pr(C_p \in \cI)=(1-p)^{|C|-|U|}$. The proof of this proposition uses an isoperimetric inequality to essentially show this simple example is the worst case.

We are now ready to prove the upper bound on $\Ex[w_q(\cK_i^{(1)})]$.

\begin{lemma}\label{lem:level_one}
$$\Ex[w_q(\cK_i^{(1)})]\leq 2(i+1)\alpha q |C|$$
\end{lemma}
\begin{proof}
Fix an instance of $X_1,\ldots, X_i$ and let $U_i=\bigcup_{j=1}^i X_j$. First we use condition~\eqref{eq:prob_lb} and the fact $|E|\geq 2$ for all $E\in \cG$ to say that $\Pr(v \in C_p \, |\, C_p \in \cI(\cG))\geq (1-\alpha) p ,$ since $\{v\} \in \cI(\cG)$ for all $v \in C$. This gives us $$\Ex\bigl[|C_p| \mid C_p \in \cI(\cG)\bigr]\geq (1-\alpha)p |C| $$ which we may combine with Proposition~\ref{prop:key} to say that $$\Pr(C_p \in \cI(\cG))\geq (1-p)^{\alpha |C|} \, .$$

This fact can be use directly to bound directly \begin{equation}\label{eq:propapp}
(1-p)^{\alpha |C|}\Pr(U_i\subset C_p \, |\, C_p \in \cI(\cG))\leq  \Pr(U_i\subset C_p \, \wedge \, C_p \in \cI(\cG))=p^{|U_i|}\Pr(C_p \in \cI(\cG)\, |\, U_i\subset C_p)\, .
\end{equation}
Now we remark that for all $Y\supseteq U_i$ we have $Y\in \cI(\cG)$ if and only if $Y\in \cI(\cK_i)$. First since $\cK_i$ is a cover for $\cG$ we have $\cI(\cK_i)\subset \cI(\cG)$. On the other hand, for any $F\in \cK_i$ we have $F\cup U_i\not \in \cI(\cG)$, using Lemma~\ref{lem:ind}, which shows for any $Y\in \cI(\cG)$, with $U_i \subset Y$, $F\not \subset Y$ and so $Y\in \cI(\cK_i)$. This gives the identity $$\Pr(C_p \in \cI(\cG)~|~U_i\subset C_p)=\Pr(C_p \in \cI(\cK_i))\leq (1-p)^{|\cK_i^{(1)}|}\, .$$
Together with~\eqref{eq:propapp} this implies 
\begin{equation}\label{eq:ubprobUi}
\Pr(U_i\subset C_p \, |\, C_p \in \cI(\cG))\leq p^{|U_i|}(1-p)^{-\alpha |C|+|\cK_i^{(1)}|}
\end{equation}

To bound~\eqref{eq:ubprobUi} from the other side we just use~\eqref{eq:prob_lb}, since by Lemma~\ref{lem:ind} we have $U_i\in \cI(\cG)$, $$\Pr(U_i\subset C_p ~|~ C_p \in \cI(\cG))\geq (1-\alpha)^{|U_i|}p^{|U_i|}\, .$$ So cancelling the $p^{|U_i|}$ term we obtain $$(1-\alpha)^{|U_i|}\leq  (1-p)^{-\alpha |C|+|\cK_i^{(1)}|}$$ and taking logs we get that $$ \log(1-\alpha)|U_i|\leq \log(1-p)|\cK_i^{(1)}|-\log(1-p)\alpha |C|\, .$$ Finally, since $0<p<\alpha<1/2$ we obtain $$ |\cK_i^{(1)}|\leq \alpha |C|+\frac{2\alpha}{p}\sum_{j=1}^i |X_j|$$ for any fixed instance of $X_1,\ldots, X_i$. Taking expectations over $X_1,\ldots, X_i$ on both sides we then get that $$ \Ex |\cK_i^{(1)}|\leq \alpha |C|+\frac{2\alpha}{p}\sum_{j=1}^i \Ex |X_j|\leq 2(i+1)\alpha |C|\, ,$$ since $\Ex |X_j| \leq p|C|$, by Harris' inequality. Multiplying both sides by $q$ then gives the desired result.
\end{proof}

\subsection{Defining the cover}

We now start the process of defining the cover $\cF$. We will let $\cG_0=\Min\cG^{\leq r}$ and define parameters $k_1=r$ and $k_{i+1}= \left\lfloor\left(1-\frac{1}{\log |C|}\right)k_{i}\right\rfloor$ and let $s$ be such that $k_s=1$. Notice in particular that we will have $s\leq (\log r)(\log |C|)$ which will give the dependence in Lemma~\ref{lem:main}.

We define the auxiliary hypergraph $$\cG_i^*:=\Min \{E\setminus X_i:~E\in \cG_{i-1}\}$$ which is an initial cover of $\cG_{i-1}$. Unfortunately we can't do the switching argument directly on $\cG_i^*$ since its edges might not be minimal in $\cK_i$. For each $I\in \cI(\cK_{i-1})$ and $F\in \cF_i$ (for some family $\cF_i$ we will define shortly), our main argument switches $(I,F)$ for $(I\cup F \setminus \{u\}, \{u\})$, for some $u\in F$, as in Lemma~\ref{lem:simple-switching}. When doing this switching we would like to maintain that $I\cup F \setminus \{u\}\in \cI(\cK_{i-1})$, and for this we will need that $F$ is minimal in $\cK_{i}$.  Therefore we will then need to refine $\cG_i^*$ to $$\cK_i^*=\{F:~F\in \cK_{i},~ F\subset F'\in \cG_i^*\}\, $$ which satisfies $\cK_i^*\subset \cK_i$.
Finally define $$\cF_i =(\cK_i^*)^{>k_{i+1}}$$ 
and $$\cG_i =(\cK_i^{*})^{\leq k_{i+1}}$$ 
whose union form a cover of $\cG_{i-1}$, as we can see in the next lemma.

Now we can show that $\cF_i\cup \cG_i$ are in fact covers for $\cG_{i-1}$
\begin{lemma}\label{lem:cover}
$\cF_i\cup \cG_i$ is a cover for $\cG_{i-1}$
\end{lemma}
\begin{proof}
It's clear that $\cG_i^*$ is a cover for $\cG_{i-1}$. Now, for all $F'\in \cG_i^*$ notice that $F'=E'\setminus X_i$ for some  $E'\in \cG_{i-1}$ and that $\cG_{i-1}\subset \cK_{i-1}$. So by taking $E\subset F' \cup X_i$, with $E\in \cK_{i-1}$, with $F=E\setminus X_i$ minimal there is $F\in \cK_{i}$ with $F\subset F'$. In this case $F\in \cK_i^*$, which shows $\cK_i^*=\cF_i\cup \cG_i$ is a cover for $\cG_{i}^*$, and so it's also a cover for $\cG_{i-1}$.
\end{proof}

Define then $$\cF=\bigcup_{i=1}^{s}\cF_i$$ we have the following immediate corollary.
\begin{corollary}\label{cor:cover}
$\cF$  is a cover for $\cG^{\leq r}$.
\end{corollary}
\begin{proof}
Assume by induction that $$\bigcup_{j=1}^{i}\cF_j \cup \cG_i$$ is a cover for $\cG^{\leq r}$. The base case is clear since $\cG_0=\Min \cG^{\leq r}$. Then by Lemma~\ref{lem:cover} it holds that $\cF_{i+1}\cup \cG_{i+1}$ is a cover for $\cG_i$ which shows the induction step. Finally we remark that $\cG_s=\emptyset$, since $X_s\in \cI(\cK_{s-1})$,  $k_{s+1}=0$ and so there is no $E\in \cK_{s-1}$ such that $|E\setminus X_s|\leq k_{s+1}$. Therefore $$\cF=\bigcup_{j=1}^{s}\cF_j=\bigcup_{j=1}^{s}\cF_j \cup \cG_s $$ is a cover for $\cG^{\leq r}$.
\end{proof}

\subsection{Bounding the weight of the cover}
In this subsection we will show the following lemma, which bounds the weight of the cover and is the last piece missing in the proof.
\begin{lemma}\label{lem:switching_packaged}
$$\Ex[w_q(\cF)]\leq \sum_{i=1}^s 2^{-k_i+1}\Ex[w_q(\cK_i^{(1)})]$$
\end{lemma}
At this point we are able to quickly put the pieces together to deduce Lemma~\ref{lem:main}.
\begin{proof}[Proof of Lemma~\ref{lem:main}]
By Corollary~\ref{cor:cover} we have that $\cF$ is a cover for $\cG^{\leq r}$. Now let $q=p/16$ and also notice that $s\leq \kappa=(\log |C|)(\log r)$. We have $$\Ex [w_{q}(\cF)]\leq \sum_{i=1}^s 2^{-k_i+1}\Ex[w_q(\cK_i^{(1)})]\leq \sum_{i=1}^s 2^{-k_i+2}(i+1)\alpha q |C|\leq 16 \kappa \alpha q |C|$$ using in the first inequality Lemma~\ref{lem:switching_packaged} and in the second one Lemma~\ref{lem:level_one}. Therefore there exists some realization of $\cF$ with $w_{p/16}(\cF)\leq \kappa \alpha p |C|$.
\end{proof}

To prove Lemma~\ref{lem:switching_packaged} we first split $\cF=\bigcup_{i=1}^s \cF_i$. Next we  split each $$\cF_i=\bigcup_{j=0}^{\big\lfloor \frac{k_i}{ \log |C|}\big\rfloor} \cF_i^{(k_i-j)},$$ since all edges of $\cF_i$ have size $k_i-j$ for some $0\leq j\leq \lfloor \frac{k_i}{ \log |C|}\rfloor$. 

To bound $w_q(\cF_i)$ we want to do a switching argument, switching $I\in \cI(\cK_{i-1})$ for another independent set $J\in \cI(\cK_{i-1})$, as in Lemma~\ref{lem:simple-switching}. To do it we will want to take $F\in \cF_i^{(k_i-j)}$ and look at $J=I\cup F \setminus \{u\}$, for some $u\in F$. Leaving a vertex outside will guarantee that $J$ is still independent in $\cK_{i-1}$, moreover now $\{u\}\in \cK_i$ if $X_i=J$. 

So mapping $(I,F)$ to $(J, \{u\})$ will allow us to compare $ \Ex\, w_q(\cF_i^{(k_i-j)})$ to $\Ex\, w_q(\cK_i^{(1)})$. However, an additional issue we need to solve is that $F$ might originate from some edge $E\in \cK_{i-1}$ which is very large, in this case there could be too many possible pairs $(I,F)$ being mapped to the same pair $(J,\{u\})$. To solve this problem we will use the fact that for all $F\in \cF_i$ there exists some $E'\setminus I = F'\in \cG_i^*$, with $E'\in \cG_{i-1}$ and $F\subset F'$. So we will also record $E'\setminus F$, which is small since $|E'\setminus F|< k_i-k_{i+1}\leq \lceil \frac{k_i}{\log |C|}\rceil$. We will show that with this additional data we can always recover $F$.

In the proof we will use the following simple observation various times.
\begin{lemma}
$\cK_i$, $\cG_i^*$ and $\cK_i^*$ are antichains.
\end{lemma}
\begin{proof}
We remark that the family of minimal elements is always an antichain, and $\cK_i$, $\cG_i^*$ are of the form $\Min$ of some family and $\cK_i^*\subset \cK_i$.
\end{proof}

Let $\cF_i(I)$, $\cG_i^*(I)$, $\cK_i(I)$ denote the instances of these hypergraphs when $X_i=I$ (we will assume throughout this subsection we conditioned on $X_1,\ldots X_{i-1}$). Now we prove a lemma in the spirit of Lemma~\ref{lem:switching-PP} which controls the expected $q$-weight of $$\cF_i^{(k_i-j)}:=\{F\in \cF_i:\, |F|=k_i-j\}\, ,$$ for each $0\leq j<k_i-k_{i+1}$.

\begin{lemma}\label{lem:key-switching}
For all $0\leq j< k_i-k_{i+1}$ it holds that
$$\Ex\big[w_q(\cF_i^{(k_i-j)})\big]\leq \binom{|C|}{\leq j}\left(\frac{q}{p}\right)^{k_i-j-1}\Ex\big[w_q(\cK_i^{(1)})\big] \, . $$
\end{lemma}
\begin{proof}
As in the proof of Lemma~\ref{lem:simple-switching} we define the family of legal pairs to be $$\cL_m:=\big\{(I,F):~I\in \cI_m(\cK_{i-1})~\text{and}~ F\in \cF_i^{(k_i-j)}(I)\big\}\, .$$ Again, our goal will be to compare the number of these legal pairs with the size of $$\cQ_{m+k_i-j-1}:= \{(J,\{u\}):~J\in \cI_{m+k_i-j-1}(\cK_{i-1})~\text{and}~ \{u\}\in \cK_i^{(1)}(J)\}\, .$$ More precisely we will show that \begin{equation}\label{eq:LmQm}
|\cL_m|\leq \binom{|C|}{\leq j}|\cQ_{m+k_i-j-1}|\, .
\end{equation}
In this case we obtain \begin{align*}
&\Ex\big[w_q(\cF_i^{(k_i-j)})\big]= \frac{q^{k_i-j}}{Z_{\cK_{i-1}}(\lambda)}\sum_{m}|\cL_m|\lambda^m  \leq \binom{|C|}{\leq j}\frac{q^{k_i-j}}{Z_{\cK_{i-1}}(\lambda)}\sum_{m}|\cQ_{m+k_i-j-1}|\lambda^m\\ &= \binom{|C|}{\leq j}\left(\frac{q}{\lambda}\right)^{k_i-j-1}\frac{q}{Z_{\cK_{i-1}}(\lambda)}\sum_{m}|\cQ_{m+k_i-j-1}|\lambda^{m+k_i-j-1} \leq \binom{|C|}{\leq j}\left(\frac{q}{p}\right)^{k_i-j-1}\Ex\big[w_q(\cK_i^{(1)})\big]\, .
\end{align*}

So we move on to showing that~\eqref{eq:LmQm} holds. First we fix for each $(I,F)\in \cL_m$ some $F'\in \cG_i^*(I)$ such that $F\subset F'$, some $E'\subset I\cup F'$, with $E'\in \cG_{i-1}$, and $u\in F$. Now we define the map $$\phi: \cL_m \to \cQ_{m+k_i-j-1}\times \binom{C}{\leq j}$$ by $$\phi(I,F)=(I\cup F \setminus \{u\}, \{u\}, E'\setminus F),$$ we will show this map is well-defined and it's an injection, which immediately implies the desired bound on $|\cL_m|$. In other words we need to show for every $(J,\{u\}, T)$, such that $\phi(I,F)=(J,\{u\}, T)$, that $(J, \{u\},T)\in \cQ_{m+k_i-j-1}\times \binom{C}{\leq j}$ and $I,F$ is unique.

{\center\scalebox{0.75}{%
\begin{tikzpicture}
  \InitialDiagram
  \begin{scope}[xshift=11.60cm]
    \ModifiedDiagram
  \end{scope}

  \draw[pointGray, line width=1.2pt, -{Stealth[length=3mm]}]
    (9.50,3.15)
    .. controls (9.78,3.50) and (10.05,2.82) .. (10.35,3.15)
    .. controls (10.50,3.30) and (10.70,3.15) .. (10.95,3.15);

  \node[
    font=\small,
    text=pointGray,
    align=center,
    text width=20cm,
    anchor=north
  ] at (10.30,-1.35)
    {This figure was hand-drawn and converted to TikZ using ChatGPT.};
\end{tikzpicture}%
}}
\vspace{3mm}

To see that $\phi$ is well defined first notice $J=I\cup F \setminus \{u\}\in \cI(\cK_{i-1})$, since if there was any $K\in \cK_{i-1}[J]$ we would have $K'\subset K\setminus I \subsetneq F$ for some $K'\in \cK_i(I)$. This contradicts the fact $F\in \cK_i(I)$, since $\cK_i(I)$ is an antichain. We have $|J|=m+k_i-j-1$ since $|F\setminus \{u\}|=k_i-j-1$ and $I$ and $F$ are disjoint. Finally, by taking $E\setminus I=F$ for some $E\in \cK_{i-1}$ we have that $\{u\}=E\setminus J\in \cK_i(J)$ and $|E'\setminus F|\leq j$.

Now we move on to showing $\phi$ is injective. Given $$(J,\{u\},T)\in \cQ_{m+k_i-j-1}\times \binom{C}{\leq j}$$ if $\phi(I,F)=(J,\{u\},T)$, we have that $F\cap T=\emptyset$ and there exists $E'\in \cG_{i-1}$ with $E'=F\cup T$, by the definition of $T$ and the map $\phi$. Additionally let 
$$Z:= J\cup \{u\} \cup T$$ 
and notice $E'\subset Z$. We observe that there also exists some canonical $F'\in \cG_i^*(I)$, that we fixed for $(I,F)$, such that $I\cup F'=Z$ and $F\subset F'$.  In this case, take any $E''\in \cG_{i-1}[Z]$ with $T\subset E''$, we will show that $E''=E'$, so there is a unique choice for $E'$ given $(J,\{u\},T)$. It holds that $F'=E''\setminus I\subset E''$, since there exists 
$$F''\subset E''\setminus I\subset F'$$
with $F''\in \cG_i^*(I)$ which implies $F''=F'$ using that $\cG_i^*(I)$ is an antichain. Since $T\subset E''$ and $F\subset F'\subset E''$ we must have  $E'=T\cup F\subset E''$, but since $\cG_{i-1}$ is an antichain this implies $E''=E'$. Therefore, there is a unique choice for $E'$ given $(J,\{u\},T)$, set $F=E'\setminus T$ and $I=J\setminus F$, and this gives the unique pair satisfying $\phi(I,F)=(J,\{u\},T)$.

\end{proof}

To finish the proof of Lemma~\ref{lem:switching_packaged} we apply Lemma~\ref{lem:key-switching} and use our choice of $k_i$.

\begin{proof}[Proof of Lemma~\ref{lem:switching_packaged}]
Recall that $k_{i+1}=\left\lfloor \left(1-\frac{1}{\log |C|}\right)k_i \right\rfloor$. We remark that if $k_i\geq \log |C|$ we have $$\Ex[w_q(\cF_i)]= \sum_{j=0}^{k_i/\log |C|}\Ex[w_q(\cF_i^{(k_i-j)})]\leq \sum_{j=0}^{k_i/\log |C|}\binom{|C|}{\leq j}\left(\frac{q}{p}\right)^{k_i-j-1}\Ex[w_q(\cK_i^{(1)})] \, ,$$ by Lemma~\ref{lem:key-switching}. Then using $q/p\leq 1/16$ we get $$\sum_{j=0}^{k_i/\log |C|}\binom{|C|}{\leq j}\left(\frac{q}{p}\right)^{k_i-j-1}\leq \sum_{j=0}^{k_i/\log |C|}(16(|C|+1))^{j} 2^{-4k_i+4}\leq 2^{-k_i+1}$$ whenever $k_i\geq \log |C|$.

If $k_i<\log |C|$ then $k_{i+1}=k_{i}-1$ and so $$\Ex[w_q(\cF_i)]= \Ex[w_q(\cF_i^{=k_i})]\leq \left(\frac{q}{p}\right)^{k_i-1}\Ex[w_q(\cK_i^{(1)})]\leq 2^{-k_i+1}\Ex[w_q(\cK_i^{(1)})]\, .$$

Putting this together we get that
$$\Ex[w_q(\cF)]\leq \sum_{i=1}^s \Ex[w_q(\cF_i)]\leq  \sum_{i=1}^s 2^{-k_i+1}\Ex[w_q(\cK_i^{(1)})] $$

\end{proof}

\section{Concluding Remarks}

\subsection{The usual statement of the container lemma}\label{sec:usual_HCL}
The hypergraph container lemma is normally stated assuming bounds on the codegrees of $\cH$. Let $$\Delta_\ell(\cH):= \max_{|L|=\ell} |\left\{E\in \cH:~L\subset E\right\}| $$ be the maximum codegree of a set of size $\ell$. From a slight variant of Theorem~\ref{HCL:cover} we are also able to deduce a version based on codegree bounds.
\begin{theorem}
  \label{HCL:codeg}
  Let $\cH$ be an $r$-bounded hypergraph on $n$ an vertex set $V$ and $\kappa=(\log n)(\log r)$.
  Let $0<q<\delta/(2^9 \kappa)$ and suppose $$\Delta_\ell(\cH)<  q^{\ell}\frac{e(\cH)}{\delta q n}$$ for all $1\leq \ell\leq r$, then there exists a family $\cS \subset 2^{V}$ and functions
  \[
    f \colon \cI(\cH)\to \cS
    \qquad \text{and} \qquad
    g \colon \cS\to 2^{V}
  \]
  such that:
  \begin{enumerate}[label=(\alph*)]
  \item For all $I\in \cI(\cH)$ we have $f(I)\subset I\subset g(f(I))$.\label{item:containers-codeg}
  \item \label{item:small-container}
    For every $S\in \cS$ and $C=g(S)$ it holds that $$|C|\leq n - \max \left\{\frac{\delta n}{2}, \frac{\delta (|S|-qn)}{2^9 \kappa q}\right\} $$
  \end{enumerate}
\end{theorem}  
We prove this theorem in Appendix~\ref{app:container_large_C}. In this case \ref{item:small-container} gives both an upper bound on the size of the containers, but also gives the upper bound on the  size of the fingerprint $S$ since, $$0\leq |C|\leq n - \frac{\delta (|S|- 16qn)}{2^8 \kappa q}\, .$$ Theorem~\ref{HCL:codeg} was known, but with the parameter $\kappa$ being exponential in $r$ in~\cite{BMS2015,ST2015} and polynomial in $r$~in~\cite{BS2020,CS2024}. Although this version of the lemma might be simpler to apply, we remark it wouldn't be strong enough for the applications we have for Theorem~\ref{HCL:cover}. Indeed, if $\cH$ is $r$-uniform it holds that $\Delta_1(\cH)\geq\frac{re(\cH)}{n}$ and so one must have $\delta\leq 1/r$. This statement of the hypergraph container lemma is close to tight when $\cH$ is a balanced $r$-partite hypergraph, but it can't distinguish more favorable situations from this $r$-partite example.

This condition on codegrees, for some measure on the edges of $\cH$, is equivalent (via linear duality~\cite{FKNP2021}) to stating $\cH$ doesn't have a \emph{fractional cover} with small $q$-weight. We say $\lambda:2^V \to [0,1]$ is a fractional cover for $\cH$ if for all $E\in \cH$ we have $$\sum_{\emptyset \neq T\subset E} \lambda(T)\geq 1\, ,$$ and we define its $q$-weight by $$w_q(\lambda)=\sum_{T} \lambda(T)q^{|T|}\, . $$ In most of the applications of Theorem~\ref{HCL:cover} we need to use covers instead of fractional covers. Indeed, whenever $\cH$ is $r$-uniform, by taking $\lambda(\{v\})=1/r$ for all $v\in V$ one can always produce a fractional cover satisfying $$w_q(\lambda)= qn/r\, .$$ Therefore condition~\ref{item:small-cover} would be trivially satisfied for $C=V$ whenever $\delta>1/r$, so one wouldn't be able to upper bound the size of the containers. 

\subsection{What is the optimal hypergraph container lemma?}
There are various interesting questions related to Theorem~\ref{HCL:cover} that we believe are worth exploring. For instance in~\ref{item:small-cover} in Theorem~\ref{HCL:cover} we have a small cover $\cF$ for $\cH[C]$ whenever $C=g(f(I))$. Would it be possible to get such a cover with $I\in \cI(\cF)$? Could we also obtain that $\cF$ only contains edges of uniformity at least $2$? We can obtain both of these conditions for the cover given by~\ref{HCL:hardcore}.

Another natural direction is to remove the $\log n$ dependence on the parameter $\kappa$. 

\begin{conjecture}
  \label{HCL:optimal}
  There exists an absolute constant $\beta>0$ such that for any $r$-bounded hypergraph $\cH$ on $n$ vertices, $\kappa=\beta \log r$, and for all $0<q<\delta<1/2$, there exists a family $\cS \subset 2^{V}$ and functions
  \[
    f \colon \cI(\cH)\to \cS
    \qquad \text{and} \qquad
    g \colon \cS\to 2^{V}
  \]
  such that:
  \begin{enumerate}[label=(\alph*)]
  \item
    Each $S \in \cS$ has at most $\kappa q  n/ \delta$ elements.
  \item For all $I\in \cI(\cH)$ we have $f(I)\subset I\subset g(f(I))$.
  \item
    For every $I\in \cI(\cH)$ and $C=g(f(I))$ there exists a hypergraph $\cF$ with
    \[
      w_q(\cF) \le \delta q|C|
    \]
    that covers $\cH[C]$.
  \end{enumerate}
\end{conjecture}

If true, this would be optimal with respect to its dependence on the uniformity of $\cH$. There are other ways one could want the container lemma to be optimal. One example is that in many applications one needs to iterate the container lemma and this leads to some logarithmic loss. In some cases, even applications of graph containers incur some logarithmic loss, this is very relevant for instance in the applications to lower bounds on Ramsey numbers. Even finding the correct statement of an optimal hypergraph container lemma in this respect is an interesting question.

\appendix 

\section{Linear bounds via switching}\label{app:GPT-proof}
In this appendix we present a slightly modified version of the argument GPT gave which proves a linear dependence on $r$.

\begin{theorem}
  \label{HCL:cover-linear}
  Let $\cH$ be an $r$-uniform hypergraph with a finite vertex set $V$.
  For every $0<q<\delta<1/2$, there exists a family $\cS \subset 2^{V}$ and functions
  \[
    f \colon \cI(\cH)\to \cS
    \qquad \text{and} \qquad
    g \colon \cS\to 2^{V}
  \]
  such that:
  \begin{enumerate}[label=(\alph*)]
  \item
    \label{item:small-fingerprint-linear}
    Each $S \in \cS$ has at most $8 q r|V|/ \delta$ elements.
  \item For all $I\in \cI(\cH)$ we have $f(I)\subset I\subset g(f(I))$.
  \item \label{item:small-cover-linear}
    For every $I\in \cI(\cH)$ and $C=g(f(I))$ there exists a hypergraph $\cF$ with
    \[
      w_q(\cF) \le \delta q|C|
    \]
    that covers $\cH[C]$.
  \end{enumerate}
\end{theorem}
To prove this we will need a slightly different version of Theorem~\ref{HCL:hardcore}, which follows from the same proof as Theorem~B in~\cite{CS2024}.
\begin{theorem}
  \label{HCL:hardcore-vertex}
  Let $\cH$ be an $r$-uniform hypergraph with a finite vertex set $V$.
  For every $0<p<\alpha<1/2$, there exists a family $\cS \subset 2^{V}$ and functions
  \[
    f \colon \cI(\cH)\to \cS
    \qquad \text{and} \qquad
    g \colon \cS\to 2^{V}
  \]
  such that:
  \begin{enumerate}[label=(\alph*)]
  \item
    \label{item:small-fingerprint-hardcore-vtx}
    Each $S \in \cS$ has at most $p|V|/ \alpha$ elements.
  \item For all $I\in \cI(\cH)$ we have $f(I)\subset I\subset g(f(I))$.
  \item \label{item:good-prob}
    For every $I\in \cI(\cH)$ and $C=g(f(I))$ there exists a hypergraph $\cG$, with uniformity at most $r$, that covers $\cH[C]$ and such that for all $u\in C$ we have
    \[
      \Pr(u\in  C_p~|~C_p\in \cI(\cG))\geq (1-\alpha)p
    \]
  \end{enumerate}
\end{theorem}
The reason Theorem~\ref{HCL:hardcore} doesn't imply Theorem~\ref{HCL:hardcore-vertex} is that in Theorem~\ref{HCL:hardcore} the uniformity of the edges of $\cG$ is unbounded.

To prove Theorem~\ref{HCL:cover-linear} we first apply Theorem~\ref{HCL:hardcore-vertex} with $q=p/r$ and $\delta=8\alpha$. Fix $\cG$ and $C$ given by Theorem~\ref{HCL:hardcore-vertex}. As in Lemma~\ref{lem:simple-switching}, let $X\sim C_p~|~C_p\in \cI(\cG)$ and $$\cF=\Min\{E\setminus X :~E\in \cG\}\, .$$ To finish the proof then we just need the following lemma, which we will use together with Lemma~\ref{lem:simple-switching}.
\begin{lemma}\label{lem:level_one_vtx}
$$\Ex[w_q(\cF^{(1)})]\leq  q\sum_{u\in C}\left(1-\frac{\Pr(u\in X)}{p}\right)\leq \alpha q |C|$$
\end{lemma}
\begin{proof}
We remark that $$ \Ex[w_q(\cF^{(1)})]\leq q\sum_{u\in C}\Pr( X \cup \{u\} \not \in \cI(\cG)) =q\sum_{u\in C}\left(1-\Pr( X \cup \{u\} \in \cI(\cG))\right)\, .$$
On the other hand $$\frac{\Pr(u\in X)}{p}=  \frac{\Pr(u\in C_p ~\wedge~ C_p \in \cI(\cG))}{ p \cdot \Pr(C_p \in \cI(\cG))}= \frac{\Pr(C_p \cup \{u\} \in \cI(\cG))}{ \Pr(C_p \in \cI(\cG))}= \Pr( X \cup \{u\} \in \cI(\cG))$$ which implies the conclusion by just rearranging the equation. Finally using~\ref{item:good-prob} we have that $\Pr( X \cup \{u\} \in \cI(\cG))\geq 1-\alpha$ which implies that $$q\sum_{u\in C}\left(1-\Pr( X \cup \{u\} \in \cI(\cG))\right)\leq \alpha q |C| $$
\end{proof}

\begin{proof}[Proof of Theorem~\ref{HCL:cover-linear}]
Apply Theorem~\ref{HCL:hardcore-vertex} with $p=qr$ and $\alpha=\delta/8$. For each $S\in \cS$ and $C=g(S)$ we take the cover $\cF$ of $\cG$, which covers $\cH[C]$. Then by Lemma~\ref{lem:simple-switching} and Lemma~\ref{lem:level_one_vtx} we have that $$\Ex w_q(\cF)\leq \sum_{k=1}^r \binom{r}{k-1}\left(\frac{q}{p}\right)^{k-1}\Ex[w_q(\cF^{(1)})]\leq \alpha q |C|  \sum_{k=1}^r \binom{r}{k-1}\left(\frac{q}{p}\right)^{k-1}\leq \delta q |C|\, .  $$
\end{proof}

\section{Stronger containers when $|C|$ is close to $n$}\label{app:container_large_C}
In situations where the containers $C$ have size very close to $n$, one can obtain stronger bounds on the size of the $S\in \cS$. More precisely one can obtain the following modification of Theorem~\ref{HCL:hardcore}.
\begin{theorem}[Theorem E in~\cite{CS2024} modified]
  \label{HCL:hardcore-modified}
  Let $\cH$ be a hypergraph with an $n$ vertex set $V$.
  For every $0<p<\alpha<1/2$, there exists a family $\cS \subset 2^{V}$ and functions
  \[
    f \colon \cI(\cH)\to \cS
    \qquad \text{and} \qquad
    g \colon \cS\to 2^{V}
  \]
  such that:
  \begin{enumerate}[label=(\alph*)]
  \item
    \label{item:small-fingerprint-hardcore-modified}
    Each $S \in \cS$ and $C=g(S)$ satisfy $|S|\leq p|C|+p(n-|C|)/ \alpha$.
  \item For all $I\in \cI(\cH)$ we have $f(I)\subset I\subset g(f(I))$.
  \item \label{item:good-prob-all-modified}
    For every $I\in \cI(\cH)$ and $C=g(f(I))$ there exists a hypergraph $\cG$, with $|E|\geq 2$ for all $E\in \cG$, that covers $\cH[C]$ and such that for all $X\in \cI(\cG)$ we have
    \[
      \Pr(X\subset C_p~|~C_p\in \cI(\cG))\geq (1-\alpha)^{|X|}p^{|X|}
    \]
  \end{enumerate}
\end{theorem}
\begin{proof}[Sketch proof]
The proof is exactly the same as the proof of Theorem~E presented in~\cite{CS2024}, with the only change being how one bounds the size of $S\in \cS$. The definition of $\cH_J$ is the same as in~\cite{CS2024} and we have $$\Pr(V_p \in \cI(\cH_J))\leq (1-\alpha)^{|S|}$$ with the same proof. The difference is that to lower bound we use Proposition~\ref{prop:key} and get $$\Pr(V_p \in \cI(\cH_J))\geq (1-p)^{n-|C|+\alpha |C|}\, .$$ By rearranging these inequalities we obtain $$|S|\leq p|C|+p(n-|C|)/ \alpha \, .$$
\end{proof}

Now combining Theorem~\ref{HCL:hardcore-modified} with Lemma~\ref{lem:main}, using the same proof as of Theorem~\ref{HCL:cover} one may obtain.
\begin{theorem}
  \label{HCL:cover-modified}
  Let $\cH$ be an $r$-bounded hypergraph with an $n$ vertex set $V$ and $\kappa=(\log n)(\log r)$.
  For every $0<q<\delta<1/2$ and $q<\delta/(2^8\kappa)$, there exists a family $\cS \subset 2^{V}$ and functions
  \[
    f \colon \cI(\cH)\to \cS
    \qquad \text{and} \qquad
    g \colon \cS\to 2^V
  \]
  such that:
  \begin{enumerate}[label=(\alph*)]
  \item
    \label{item:small-fingerprint-modified}
    Each $S \in \cS$ has at most $16 q n+ 2^{8} q \kappa (n-|C|)/ \delta$ elements.
  \item For all $I\in \cI(\cH)$ we have $f(I)\subset I\subset g(f(I))$.\label{item:containers-modified}
  \item \label{item:small-cover-modified}
    For every $I\in \cI(\cH)$ and $C=g(f(I))$ there exists a hypergraph $\cF$ with
    \[
      w_q(\cF) \le \delta q|C|
    \]
    that covers $\cH[C]$.
  \end{enumerate}
\end{theorem}

\begin{proof}[Sketch proof]
Since $q<\delta/(2^8\kappa)$, we can use Theorem \ref{HCL:hardcore-modified} and set  $p=16q$ and $\alpha = \delta/16\kappa$, we get three conditions in theorem \ref{HCL:hardcore-modified}, $(a)$ and $(b)$ are the same after change the parameter. For $(c)$ we get a hypergraph $\cG$ such that \[
      \Pr(X\subset C_p~|~C_p\in \cI(\cG))\geq (1-\delta/16\kappa)^{|X|}p^{|X|}\, ,
    \] using lemma \ref{lem:main} on $\cG$ we get a cover $\cF$ for $\cG^{\leq r}$ so for $\cH[C]$ with $w_q(\cF)\leq \delta q|C|$, this gives $(c)$.

\end{proof}

Finally we can present the proof of Theorem~\ref{cor:prob_bound}, again by union bounding over fingerprints $S\in \cS$.
\begin{proof}[Proof of Theorem~\ref{cor:prob_bound}]

First we remark that if $q\geq \delta/(2^8\kappa)$ then $p\geq 1$ and so the conclusion is trivial, so we may assume that $q< \delta/(2^8\kappa)$.

Using theorem \ref{HCL:cover-modified} on $\cH$ with parameter $q$ and $\delta$, we obtain a family of containers. For each container $C=g(S)$, for $S\in \cS$, it holds that $|C|\leq (1-2\delta) n$. 
Indeed, $\cF \cup \{\{x\}:~x \not\in C\}$ is a cover of $\cH$ has weight $\delta qn+q(n-|C|)$ and must have weight at least $4\delta q n$. At same time whenever $|S|\geq 2^9\kappa q n$, $$\frac{\delta |S|}{2^9\kappa q}\leq \frac{\delta(|S|-16qn)}{2^8\kappa q}\leq n-|C|$$ by $(a)$. Let $s_0=2^{10}\kappa q n$ and $s_1=2^{9} q \kappa n/ \delta$ take a union bound for all containers gives 
\begin{align*}
\Pr(V_{p}\in \cI(\cH)) \leq   \sum_{S\in \cS}\Pr(S\subset V_p \, \wedge \, V_p\subset g(S))  \leq \sum_{j=0}^{s_0} \binom{n}{j}p^j \exp(-2\delta p n)+ \sum_{j=s_0+1}^{s_1} \binom{n}{j}p^j \exp\left(-\frac{\delta p j}{2^9\kappa q}\right) \, .
\end{align*}
Bounding this final sum gives us the desired upper bound.

\end{proof}

We can also deduce Theorem~\ref{HCL:codeg} quickly from Theorem~\ref{HCL:cover-modified}.

\begin{proof}[Proof of Theorem \ref{HCL:codeg}]

Since $q<\delta/(2^9\kappa)=(\delta/2)/(2^8\kappa)$, we can apply Theorem~\ref{HCL:cover-modified} with $\delta/2$ in place of $\delta$. Now we get a family of containers satisfy (a) and their cheap covers. Let $C$ be one of the container and $\cF$ be a cover of $\cH[C]$ we get from Theorem~\ref{HCL:cover-modified}. Note that $\cF \cup \{\{x\}:~x \not\in C\}$ is a always a cover of $\cH$. We claim
    $$w_q(\cF)+q(n-|C|)\geq \delta qn\, .$$
Indeed, we can using the codegree condition to bound the efficiency of $\cG := \cF \cup \{\{x\}:~x \not\in C\}$ as 
$$e(\cH)\leq \sum_{T\in\cG} d(T)\leq \sum_{T\in \cG} \frac{q^{|T|-1}e(\cH)}{\delta n}= \frac{w_q(\cG)\,e(\cH)}{\delta qn}\leq \frac{\big(w_q(\cF)+q(n-|C|)\big)\,e(\cH)}{\delta qn}\, .$$

Since we have $w_q(\cF)\leq \delta q|C|/2$ from Theorem~\ref{HCL:cover-modified} (c), we know $$n-|C|\geq \delta n-\frac{\delta |C|}{2}\geq \frac{\delta n}{2}\, .$$

From Theorem~\ref{HCL:cover-modified} (a) we know each $S \in \cS$ has at most $16 q n+ 2^{9} q \kappa (n-|C|)/ \delta$ elements, this will also lower bound $n-|C|$ as $$n-|C|\geq \delta(|S|-16qn)/(2^{9}\kappa q).$$

\end{proof}


\begin{thebibliography}{99}

\bibitem{AB2022}
P.~Allen and J.~B\"ottcher,
\emph{Partition universality for graphs of bounded degeneracy and degree},
arXiv:2211.15819, 2022.
\url{https://arxiv.org/abs/2211.15819}.

\bibitem{ALWZ2021}
R.~Alweiss, S.~Lovett, K.~Wu and J.~Zhang,
\emph{Improved bounds for the sunflower lemma},
Ann. of Math. \textbf{194} (2021), no.~3, 795--815.
\href{https://doi.org/10.4007/annals.2021.194.3.5}{doi:10.4007/annals.2021.194.3.5}.

\bibitem{ACDFM2025}
L.~Arag\~ao, M.~Campos, G.~Dahia, R.~Filipe and J.~P.~Marciano,
\emph{An exponential upper bound for induced Ramsey numbers},
arXiv:2509.22629, 2025.
\url{https://arxiv.org/abs/2509.22629}.

\bibitem{BMS2015}
J.~Balogh, R.~Morris and W.~Samotij,
\emph{Independent sets in hypergraphs},
J. Amer. Math. Soc. \textbf{28} (2015), no.~3, 669--709.
\href{https://doi.org/10.1090/S0894-0347-2014-00816-X}{doi:10.1090/S0894-0347-2014-00816-X}.

\bibitem{BMS-survey}
J.~Balogh, R.~Morris and W.~Samotij,
\emph{The method of hypergraph containers},
arXiv:1801.04584, 2018.
\url{https://arxiv.org/abs/1801.04584}.

\bibitem{BS2020}
J.~Balogh and W.~Samotij,
\emph{An efficient container lemma},
Discrete Anal. (2020), Paper No.~17, 56~pp.
\url{https://arxiv.org/abs/1910.09208}.

\bibitem{Bell2023}
T.~Bell,
\emph{The Park--Pham theorem with optimal convergence rate},
Electron. J. Combin. \textbf{30} (2023), no.~2, Paper No.~P2.25.
\href{https://doi.org/10.37236/11600}{doi:10.37236/11600}.

\bibitem{B1981}
B.~Bollob\'as,
\emph{Threshold functions for small subgraphs},
Math. Proc. Cambridge Philos. Soc. \textbf{90} (1981), no.~2, 197--206.
\href{https://doi.org/10.1017/S0305004100058655}{doi:10.1017/S0305004100058655}.

\bibitem{BT1987}
B.~Bollob\'as and A.~G.~Thomason,
\emph{Threshold functions},
Combinatorica \textbf{7} (1987), no.~1, 35--38.
\href{https://doi.org/10.1007/BF02579198}{doi:10.1007/BF02579198}.

\bibitem{CDMM2026+}
M.~Campos, G.~Dahia, J.~P.~Marciano and G.~Mota,
\emph{Size-Ramsey for bounded degree graphs via Containers},
In preparation.

\bibitem{CMMR2026+}
M.~Campos, P.~Morris, R.~Morris and O.~Riordan,
\emph{Universality in random graphs via Containers},
In preparation.

\bibitem{CS2024}
M.~Campos and W.~Samotij,
\emph{Towards an optimal hypergraph container lemma},
arXiv:2408.06617v2, 2024.
\url{https://arxiv.org/abs/2408.06617v2}.


\bibitem{CFNS2017}
D.~Conlon, A.~Ferber, R.~Nenadov and N.~\v{S}kori\'c,
\emph{Almost-spanning universality in random graphs},
Random Structures Algorithms \textbf{50} (2017), no.~3, 380--393.
\href{https://doi.org/10.1002/rsa.20661}{doi:10.1002/rsa.20661}.

\bibitem{ConlonGowers}
D.~Conlon and W.~T.~Gowers,
\emph{Combinatorial theorems in sparse random sets},
Ann. of Math. \textbf{184} (2016), no.~2, 367--454.
\href{https://doi.org/10.4007/annals.2016.184.2.2}{doi:10.4007/annals.2016.184.2.2}.

\bibitem{CNT2022}
D.~Conlon, R.~Nenadov and M.~Truji\'c,
\emph{The size-Ramsey number of cubic graphs},
Bull. Lond. Math. Soc. \textbf{54} (2022), no.~6, 2135--2150.
\href{https://doi.org/10.1112/blms.12682}{doi:10.1112/blms.12682}.

\bibitem{DKRR2015}
D.~Dellamonica Jr., Y.~Kohayakawa, V.~R\"odl and A.~Ruci\'nski,
\emph{An improved upper bound on the density of universal random graphs},
Random Structures Algorithms \textbf{46} (2015), no.~2, 274--299.
\href{https://doi.org/10.1002/rsa.20545}{doi:10.1002/rsa.20545}.

\bibitem{DSS}
J.~Ding, A.~Sly and N.~Sun,
\emph{Proof of the satisfiability conjecture for large $k$},
Ann. of Math. \textbf{196} (2022), no.~1, 1--388.
\href{https://doi.org/10.4007/annals.2022.196.1.1}{doi:10.4007/annals.2022.196.1.1}.

\bibitem{DP2025}
N.~Dragani\'c and K.~Petrova,
\emph{Size-Ramsey numbers of graphs with maximum degree three},
J. Lond. Math. Soc. \textbf{111} (2025), no.~3, e70116.
\href{https://doi.org/10.1112/jlms.70116}{doi:10.1112/jlms.70116}.

\bibitem{ER1960}
P.~Erd\H{o}s and A.~R\'enyi,
\emph{On the evolution of random graphs},
Publ. Math. Inst. Hungar. Acad. Sci. \textbf{5} (1960), 17--61.
\url{https://pages.cs.wisc.edu/~cs809-1/ErdosRenyi.pdf}.

\bibitem{FN2018}
A.~Ferber and R.~Nenadov,
\emph{Spanning universality in random graphs},
Random Structures Algorithms \textbf{53} (2018), no.~4, 604--637.
\href{https://doi.org/10.1002/rsa.20816}{doi:10.1002/rsa.20816}.

\bibitem{FKNP2021}
K.~Frankston, J.~Kahn, B.~Narayanan and J.~Park,
\emph{Thresholds versus fractional expectation-thresholds},
Ann. of Math. \textbf{194} (2021), no.~2, 475--495.
\href{https://doi.org/10.4007/annals.2021.194.2.2}{doi:10.4007/annals.2021.194.2.2}.

\bibitem{FK}
E.~Friedgut and G.~Kalai,
\emph{Every monotone graph property has a sharp threshold},
Proc. Amer. Math. Soc. \textbf{124} (1996), no.~10, 2993--3002.
\href{https://doi.org/10.1090/S0002-9939-96-03732-X}{doi:10.1090/S0002-9939-96-03732-X}.

\bibitem{GSS2004}
S.~Gerke, T.~Schickinger and A.~Steger,
\emph{$K_5$-free subgraphs of random graphs},
Random Structures Algorithms \textbf{24} (2004), no.~2, 194--232.
\href{https://doi.org/10.1002/rsa.20000}{doi:10.1002/rsa.20000}.


\bibitem{JKV}
A.~Johansson, J.~Kahn and V.~Vu,
\emph{Factors in random graphs},
Random Structures Algorithms \textbf{33} (2008), no.~1, 1--28.
\href{https://doi.org/10.1002/rsa.20224}{doi:10.1002/rsa.20224}.

\bibitem{KK2007}
J.~Kahn and G.~Kalai,
\emph{Thresholds and expectation thresholds},
Combin. Probab. Comput. \textbf{16} (2007), no.~3, 495--502.
\href{https://doi.org/10.1017/S0963548307008474}{doi:10.1017/S0963548307008474}.

\bibitem{KKL}
J.~Kahn, G.~Kalai and N.~Linial,
\emph{The influence of variables on Boolean functions},
in Proceedings of the 29th Annual Symposium on Foundations of Computer Science (FOCS), IEEE Computer Society, 1988, 68--80.
\href{https://doi.org/10.1109/SFCS.1988.21923}{doi:10.1109/SFCS.1988.21923}.

\bibitem{KLLM}
P.~Keevash, N.~Lifshitz, E.~Long and D.~Minzer,
\emph{Hypercontractivity for global functions and sharp thresholds},
J. Amer. Math. Soc. \textbf{37} (2024), no.~1, 245--279.
\href{https://doi.org/10.1090/jams/1027}{doi:10.1090/jams/1027}.

\bibitem{KLR1996}
Y.~Kohayakawa, T.~\L{}uczak and V.~R\"odl,
\emph{Arithmetic progressions of length three in subsets of a random set},
Acta Arith. \textbf{75} (1996), no.~2, 133--163.
\href{https://doi.org/10.4064/aa-75-2-133-163}{doi:10.4064/aa-75-2-133-163}.

\bibitem{KLR1997}
Y.~Kohayakawa, T.~\L{}uczak and V.~R\"odl,
\emph{On $K^4$-free subgraphs of random graphs},
Combinatorica \textbf{17} (1997), no.~2, 173--213.
\href{https://doi.org/10.1007/BF01200906}{doi:10.1007/BF01200906}.

\bibitem{KRSS2011}
Y.~Kohayakawa, V.~R\"odl, M.~Schacht and E.~Szemer\'edi,
\emph{Sparse partition universal graphs for graphs of bounded degree},
Adv. Math. \textbf{226} (2011), no.~6, 5041--5065.
\href{https://doi.org/10.1016/j.aim.2011.01.004}{doi:10.1016/j.aim.2011.01.004}.


\bibitem{M2019}
R.~Montgomery,
\emph{Spanning trees in random graphs},
Adv. Math. \textbf{356} (2019), Paper No.~106793, 92~pp.
\href{https://doi.org/10.1016/j.aim.2019.106793}{doi:10.1016/j.aim.2019.106793}.


\bibitem{PP2024}
J.~Park and H.~T.~Pham,
\emph{A proof of the Kahn--Kalai conjecture},
J. Amer. Math. Soc. \textbf{37} (2024), no.~1, 235--243.
\href{https://doi.org/10.1090/jams/1028}{doi:10.1090/jams/1028}.

\bibitem{RR1995}
V.~R\"odl and A.~Ruci\'nski,
\emph{Threshold functions for Ramsey properties},
J. Amer. Math. Soc. \textbf{8} (1995), no.~4, 917--942.
\href{https://doi.org/10.1090/S0894-0347-1995-1276825-6}{doi:10.1090/S0894-0347-1995-1276825-6}.

\bibitem{RS2000}
V.~R\"odl and E.~Szemer\'edi,
\emph{On size Ramsey numbers of graphs with bounded degree},
Combinatorica \textbf{20} (2000), no.~2, 257--262.
\href{https://doi.org/10.1007/s004930070024}{doi:10.1007/s004930070024}.

\bibitem{ST2015}
D.~Saxton and A.~Thomason,
\emph{Hypergraph containers},
Invent. Math. \textbf{201} (2015), no.~3, 925--992.
\href{https://doi.org/10.1007/s00222-014-0562-8}{doi:10.1007/s00222-014-0562-8}.

\bibitem{Schacht}
M.~Schacht,
\emph{Extremal results for random discrete structures},
Ann. of Math. \textbf{184} (2016), no.~2, 333--365.
\href{https://doi.org/10.4007/annals.2016.184.2.1}{doi:10.4007/annals.2016.184.2.1}.

\bibitem{Talagrand}
M.~Talagrand,
\emph{On Russo's approximate zero-one law},
Ann. Probab. \textbf{22} (1994), no.~3, 1576--1587.
\href{https://doi.org/10.1214/aop/1176988612}{doi:10.1214/aop/1176988612}.

\bibitem{Talagrand2010}
M.~Talagrand,
\emph{Are many small sets explicitly small?},
in Proceedings of the 42nd ACM Symposium on Theory of Computing (STOC), ACM, New York, 2010, 13--35.
\href{https://doi.org/10.1145/1806689.1806693}{doi:10.1145/1806689.1806693}.

\bibitem{T2022}
K.~Tikhomirov,
\emph{On bounded degree graphs with large size-Ramsey numbers},
arXiv:2210.05818, 2022.
\url{https://arxiv.org/abs/2210.05818}.

\end{thebibliography}
\end{document}